\documentclass[11pt,reqno]{amsart}

\usepackage[T1]{fontenc}
\usepackage[utf8]{inputenc}
\usepackage[margin=1in]{geometry}
\usepackage{microtype}
\usepackage{mathtools,amssymb,amsmath,amsthm}
\usepackage{enumitem}
\usepackage{booktabs,needspace}
\usepackage[section]{placeins}
\usepackage{array}
\usepackage{tikz}
\usetikzlibrary{arrows.meta,positioning,fit,calc}
\usepackage[hidelinks]{hyperref}

\usepackage{bookmark}
\usepackage{aliascnt,etoolbox}
\theoremstyle{plain}
\newtheorem{theorem}{Theorem}[section]
\newaliascnt{proposition}{theorem}
\newtheorem{proposition}[proposition]{Proposition}
\aliascntresetthe{proposition}
\newaliascnt{lemma}{theorem}
\newtheorem{lemma}[lemma]{Lemma}
\aliascntresetthe{lemma}
\newaliascnt{corollary}{theorem}
\newtheorem{corollary}[corollary]{Corollary}
\aliascntresetthe{corollary}
\newaliascnt{claim}{theorem}

\aliascntresetthe{claim}
\theoremstyle{definition}
\newaliascnt{definition}{theorem}

\aliascntresetthe{definition}
\theoremstyle{remark}
\newaliascnt{remark}{theorem}
\newtheorem{remark}[remark]{Remark}
\aliascntresetthe{remark}
\newtheorem{criterion}[theorem]{Conditional criterion}
\usepackage[capitalise,nameinlink,noabbrev]{cleveref}
\AtBeginEnvironment{criterion}{\crefalias{theorem}{criterion}}

\newcommand{\R}{\mathbb R}
\newcommand{\Z}{\mathbb Z}
\newcommand{\Pp}{\mathbb P}
\newcommand{\Ee}{\mathbb E}
\newcommand{\1}{\mathbf 1}
\newcommand{\PPP}{\operatorname{PPP}}
\newcommand{\Law}{\mathcal L}
\newcommand{\dist}{\operatorname{dist}}
\newcommand{\cF}{\mathcal F}
\newcommand{\cH}{\mathcal H}

\newcommand{\dd}{\,\mathrm d}

\newcommand{\cG}{\mathcal G}
\newcommand{\cA}{\mathcal A}
\newcommand{\cI}{\mathcal I}

\usepackage{lmodern}
\usepackage{url}

\providecommand{\ind}{\mathbf 1}

\providecommand{\cC}{\mathcal C}

\providecommand{\cV}{\mathcal V}
\providecommand{\TV}{d_{\mathrm{TV}}}
\providecommand{\Surv}{\mathsf{Surv}}
\providecommand{\essinf}{\operatorname*{ess\,inf}}
\providecommand{\esssup}{\operatorname*{ess\,sup}}
\providecommand{\Hh}{h_\sigma^0}
\providecommand{\Kk}{\mathcal K}

\providecommand{\can}{\mathrm{can}}

\DeclareMathOperator{\Aff}{Aff}

\DeclareMathOperator{\Ent}{Ent}

\providecommand{\src}[1]{\nolinkurl{#1}}
\providecommand{\lab}[1]{\nolinkurl{#1}}
\providecommand{\decl}[1]{\nolinkurl{#1}}
\hypersetup{pdfauthor={Amir Sepehri and Mehdi Afshar},pdftitle={History laws, susceptible depletion, and comparison principles in Brownian SIR Epidemics},pdfkeywords={Brownian SIR, Poisson history law, likelihood, depletion, restart comparison, asymptotic geometry}}
\begin{document}
\allowdisplaybreaks[1]
\title[History laws and comparison principles in Brownian SIR Epidemics]{History laws, susceptible depletion, and comparison principles in Brownian SIR Epidemics}
\author{Amir Sepehri}
\email{sepehri@alumni.stanford.edu}
\author{Mehdi Afshar}
\address{Department of Mathematics and Statistics, IAUZ}
\email{mehdi.afshar@iau.ac.ir}
\date{}
\begin{abstract}
We study Brownian SIR at positive removal rate below the initial Gilbert percolation threshold in dimensions $d\ge2$. Starting from finitely many fresh roots and a possibly thinned Poisson bath, we observe infections and elapsed paths and potential removal marks of roots and discovered particles. At an almost surely finite stopping time of this history, the susceptible positions are conditionally Poisson with intensity $\lambda\rho_h(y)\,dy$, given by backward Brownian avoidance. Given the record and these positions, live and susceptible particles have independent fresh Brownian increments and removal clocks.

For homogeneous one-root initialization, the missing susceptible intensity mass $D_t$ satisfies $D_t/n(t)\to1$ almost surely on survival, where $n(t)$ counts ambient infections. The probability of a fixed relative deviation at any time with $n(t)\ge m$ decays exponentially in $m$. Across finite nonempty live states with finite susceptible deficit, the same translation- and restart-invariant asymptotic survival events have positive probability.

After a live stop, we lower-bound actual continuation target-hit probabilities using homogeneous single-root reference routes. A change of measure preserves the causal reference record while controlling at most one removal clock at a time, separating the carrier-retention cost from a clock-control cost bounded by elapsed time independently of route length.
\end{abstract}
\maketitle
\section{Introduction}
After an infection has been observed, which susceptible particles can still meet its live carriers?
In Brownian SIR, contact within distance $r$ transmits infection, and the first
potential removal mark strictly after infection ends a particle's infectious life.
A past contact with an infectious particle therefore rules out an entire Brownian
trajectory for any particle that is still susceptible. Our earlier work~\cite{PaperII}
gives a strong Markov description from the full particle state. Here we observe
only the infection and the particles it has discovered. Their history determines the intensity of the remaining susceptibles. An inherited
infective can also reach a carrier early enough to change its removal time.

A particle's \emph{packet} consists of its path and its potential removal marks.
The \emph{direct elapsed record} keeps the time and, for each root and discovered
particle, its intrinsic identifier, infection time, path and marks through the
observation time. This includes marks before infection and after removal.
The identifiers do not reveal ranks or other information about undiscovered particles. All
simultaneous infections at the cut have been recorded. Let $h$ be such a record
of length $s$ at an almost surely finite stopping time of its completed filtration.
For initial susceptible intensity $\lambda\rho(y)\,dy$, $0\le\rho\le1$, and
finitely many fresh roots, Theorem~\ref{def:prop:remainder} gives the conditional
susceptible intensity $\lambda\rho_h(y)\,dy$. Write $U_h(u)$ for the union
of closed contact balls about the particles infectious at time $u$. Then
\[
 \rho_h(y)=\Ee\!\left[\rho(y+B_s)\,
 \1_{\{y+B_{s-u}\notin U_h(u)\ \text{for all }0\le u\le s\}}\right].
\]
Here $B$ is standard Brownian motion from zero. The test follows a path backward
from $y$ through the observed infectious intervals, each closed at infection and
open at removal. Given $h$, sample the susceptible positions from this Poisson
law. From these positions and the recorded live positions, run independent
Brownian increments and independent positive-time potential removal clocks.
Together the live roster and the susceptible profile specify the continuation.

The all-moving Brownian model goes back to Grimmett and Li~\cite{GL}, and marked trajectory
exploration also appears in lattice SIR~\cite{DS}. Conditional
avoidance laws have precedents in one dimension. At upward front jumps in a
permanent-conversion infection model, B\'erard and Ram\'irez identify the law
of the remaining blue trajectories by avoidance of the past front and use it
for regeneration~\cite[Proposition~5 and Sections~3.3.3--3.3.4]{BerardRamirez2016}.
In diffusion-limited aggregation, Sly computes the conditional Poisson intensity
one site ahead of the aggregate by backward random-walk avoidance~\cite[Section~2]{Sly2021}.
In SIR the forbidden region is swept out by moving carriers during their
individual infectious lifetimes. The homogeneous one-root stopped restart was proved in~\cite[Lemma~16.1]{def:Main}. Here a likelihood for weighted packets, obtained by Poisson stopping-set expansion~\cite[Appendix~A]{LastPeccatiYogeshwaran},
treats the enriched record that keeps the entire packets of discovered particles.
For physical inputs the elapsed restart law allows a thinned initial population
and several roots. It holds in every positive dimension at a strictly subcritical
dominating density, including zero removal rate. In the applications below $d\ge2$, $r>0$,
$0<\lambda<\lambda_c^{\mathrm G}(d,r)$ and $0<\alpha<\infty$.

\smallskip\noindent\emph{How much susceptible intensity has been depleted?}
For a susceptible profile $\rho$, write
\[
D(\rho)=\lambda\int_{\R^d}(1-\rho(y))\,dy.
\]
Let $V_s(h)$ be the set of ambient packets whose paths meet an infectious contact tube
recorded in $h$, and let $\nu$ be the initial ambient packet intensity.
Theorem~\ref{def:prop:remainder} gives the exact deficit update
\[
D(\rho_h)=D(\rho)+\nu(V_s(h)).
\]
When the initial deficit is finite, its increase is precisely the intensity mass tested by the
recorded infectious history.

Now start with one root in a homogeneous population. Let $n(t)$ count infected ambient
particles, excluding the root, and let $D_t=D(\rho_{h_t^0})$, where $h_t^0$ is the direct
elapsed record. In this case $D_t$ is the homogeneous packet intensity of the tested set. When
the root is isolated at time zero, $n(0)=0$ but $D_0=\lambda |B(0,r)|$ because we have tested
its whole contact ball.
Proposition~\ref{def:lem:likelihood} identifies the likelihood for changing
$\lambda$ to $e^\theta\lambda<\lambda_c^{\mathrm G}(d,r)$ on either the
elapsed or the enriched record.
It is the mean-one martingale
\[
 M_t(\theta)=\exp\{\theta n(t)-(e^\theta-1)D_t\}.
\]
The likelihood relates the realized discovery count to the total mass missing from the
conditional susceptible intensity. For each $0<\varepsilon<1$, Theorem~\ref{def:thm:deficit}
gives $c_\varepsilon>0$ such that, for every integer $m\ge1$,
\[
 \Pp\!\left(\exists t\ge0:\ n(t)\ge m,\
       |D_t/n(t)-1|\ge\varepsilon\right)\le4e^{-c_\varepsilon m},
 \qquad
 D_t/n(t)\longrightarrow1\quad\text{almost surely on survival}.
\]
The profile $\rho_{h_t^0}$ describes where this mass is missing.
For sufficiently small $\alpha$, $D_t\asymp t^d$ on the favorable growth
event of~\cite[Theorem~2.2, Lemma~8.4]{def:Main} on which the infection count is of order $t^d$.
Sections~3--5 also express the Hellinger affinity of two enriched record laws
as an expectation under the geometric-mean intensity, when all three histories
exist, and compare the entire physical future with a homogeneous refill at the
same live positions.

\smallskip\noindent\emph{Which long-time outcomes remain possible?}
An admissible state $\eta=(\mathbf x,\rho)$ has a finite nonempty list of
live positions, fresh drivers and an independent susceptible Poisson population
with $0\le\rho\le1$ and $D(\rho)<\infty$.
Let $F$ be a measurable event contained in survival, invariant under reordering
the roots, translating space, and deleting a finite past and restarting from the
live configuration. For such asymptotic events Theorem~\ref{def:thm:universality} gives
\[
 \Pp_\eta(F)>0\quad\Longleftrightarrow\quad\Pp_{\eta'}(F)>0
\]
for any two admissible states. Thus, for example, the survival-restricted laws
of the lower and upper directional speeds have the same null sets. A hole of positive
volume can make the initial Poisson laws inequivalent. Brownian motion lets us
steer a finite set of carriers, with positive probability, into a set of live
configurations from which $F$ is possible. Outside a controlled exclusion
region the prepared intensity is positive almost everywhere, so equivalence of
the Poisson laws there suffices. For a fixed event of positive probability the
lower bound is uniform when the live count and total deficit are bounded. Both diverge along
the original epidemic on survival, so this bound supplies no repeated uniform
trial there (Sections~6--8).

\smallskip\noindent\emph{Can the actual continuation reproduce a reference route?}
Return to the homogeneous one-root epidemic. At a finite elapsed-history stop
with live particles, choose one of their positions $x$ measurably from $h$.
The actual continuation $A$ inherits all live particles and the susceptible
profile $\rho_h$. In the \emph{canonical experiment}, the reference epidemic
$B$ starts only the root at $x$, in a homogeneous Poisson population at the
original density and removal rate. For a fixed closed target, let $H_A,H_B$ be the first
infectious hit times relative to the stop, with $H_A=0$ if the past already hit.
For almost every such $h$ and every finite $T\ge0$, Theorem~\ref{C:thm:c2} gives
\[
 \Pp_h^{\mathrm{phys}}(H_A\le T)
 \ge \Ee_{\mathrm{can},x}\!\left[
   \1_{\{H_B\le T\}}e^{-\alpha\beta_*}W_h(\gamma)\right].
\]
On a reference hit, $\gamma=(i_0,\ldots,i_m)$ is the selected transmitting
route from $x$, and $\beta_*$ is its last infection time (zero for the root alone).
The product $W_h(\gamma)=\prod_{j=1}^m\rho_h(X_{i_j}(0))$ is the probability
of retaining its distinct nonroot carriers at their restart positions. Recall
the isolated root at time zero. A closed ball of positive volume inside its
contact ball and away from the root has positive probability of an immediate
reference hit. The actual epidemic cannot hit it at time zero, since the root
is outside it and the susceptible intensity there vanishes.

Even a retained carrier may be infected early by another live particle and removed before its
reference transmission. The removal marks preceding a particle's reference infection do not
affect its reference infectious interval, but they can affect its actual interval if it is
infected earlier. Conditional on the appropriate exposed record, the selected unused clock
prefixes retain independent Poisson laws. The change of measure in Sections~13--14 preserves
the specified causal reference record and controls only the furthest acquired route carrier
when necessary. At most one clock is controlled at any time, giving an integrated controlled
intensity of at most $\alpha\beta_*$ and hence the factor $e^{-\alpha\beta_*}$, regardless of
the number of carriers on the route.

The shared-bath comparison in Section~13 isolates this clock-control mechanism without a
route-retention penalty. Once the finite contact geometry has been fixed, the clock argument
uses the causal ordering of the selected route and the independent unused clock prefixes.
Neither the retention cost nor the clock-control cost is shown to have uniformly sublinear
accumulation along the actual advancing epidemic.

The geometric applications in Sections~9--12 use several distinct experiments. For the actual
outbreak, the coloring clocks identify the inner and outer envelopes on the event where the
stipulated trace approximation and clock bounds hold together. For hypothetical trials, remove
every previously infected particle and start each trial from one atom of the same residual
population. At actual infection-birth times, deterministic nonnegative rational times and any
additionally specified countable family of almost surely finite stopping times of the direct
elapsed history, the spatial density of roots realizing a fixed event $F$ equals $\lambda
p_F$, where $p_F$ is its probability in the homogeneous one-root experiment. The same density
holds in the stated expanding slabs of fixed longitudinal thickness. If homogeneous one-root
survival has positive probability, the intersection and closed union of the centered envelopes
over surviving roots are deterministic balls, separately for the inner and outer envelopes.
Equality of the minimum and maximum radii is not established for either envelope type.

Finally, place a single independent root at $y$ in a fixed profile of finite deficit, with no
inherited infectives. For each fixed root-centered event its probability tends to its
homogeneous value as $|y|\to\infty$. This recovery is not asserted uniformly over the evolving
depleted profiles of the actual epidemic.

\section{Model, scope, and upstream inputs}\label{def:sec:setup}
Fix $d\ge2$, $r>0$, $0<\lambda<\lambda_c^{\mathrm G}(d,r)$ and $\alpha>0$. Each ambient particle follows an independent standard Brownian motion in $\R^d$, with initial positions a homogeneous Poisson process of intensity $\lambda$. A distinguished root starts infectious at the origin. Infection takes place on contact at distance at most $r$; simultaneous cascades are completed in causal order. Each particle has an independent rate-$\alpha$ Poisson process of potential removal marks. Its first mark after infection removes it permanently. The equivalent exponential-lifetime construction is used when convenient. Removed particles never transmit or receive infection again.

Let $\cI_t$ denote the infectious label set, $\cA(t)=\{X_i(t):i\in\cI_t\}$, $H(t)$ the cumulative infectious trace, and $N(t)$ the number of distinct infected labels, including the root. In geometric statements we may replace $H(t)$ by its closure, without changing its distance function. Write $n(t)=N(t)-1$ for the number of discovered ambient labels, and $J_t=|\cI_t|$. We use $\Surv=\{J_t>0\text{ for every }t\ge0\}$, with the completed time-zero cascade understood. For a unit vector $e$, put
\[
 h_e(t)=\sup_{x\in H(t)} x\cdot e,
 \qquad V_e^- = \liminf_{t\to\infty}h_e(t)/t,
 \qquad V_e^+ = \limsup_{t\to\infty}h_e(t)/t.
\]

\paragraph{Upstream results.} We use the results of~\cite[Propositions~8.1 and 8.3, Lemma~16.1]{def:Main}, specifically its locally finite physical construction below initial percolation, the no-removal outer-envelope input and its initialization transfer, and its homogeneous restart at an infection-history stop. The no-removal bound originates in Hartarsky--Lichev \cite[Appendix A]{def:HL}. In particular, for a one-root homogeneous bath there is a deterministic finite $V$ such that $H(t)\subset B(0,Vt)$ eventually almost surely. The same type of eventual bound holds for finitely many roots and a thinned initial Poisson population: a no-removal ancestry has a last initial root, and its suffix is contained in the no-removal process from that root with a homogeneous refill. Finitely many random onset times and root offsets can be absorbed into an eventual bound. This comparison is with SI (no removal), not an attractiveness assertion for SIR.

For sufficiently small removal rate, we also proved in~\cite[Theorem~2.2, Lemma~8.4]{def:Main}, on a favorable event $\cG_\alpha$ of positive probability, deterministic linear cumulative growth and the bounds
\begin{equation}\label{def:eq:countinput}
 c_3 t^d\le N(t)\le c_4t^d\qquad\text{eventually}.
\end{equation}
Its filled visited-block trace has deterministic inner and outer linear bounds. Section~\ref{def:sec:shapes} states its additional geometric hypotheses on one fixed positive-probability event $G$. All parameters are fixed before the asymptotic time limits.

\subsection{Marked trajectory space and finite visitor intensity}
Let $E$ be the space of pairs $w=(X,Q)$ of a continuous trajectory on $[0,\infty)$ and a locally finite potential-mark configuration. Let $\mu=\mu_\lambda$ be the intensity of the stationary marked Brownian population, that is,
\[
 \mu(dw)=\lambda\int_{\R^d}\mathbb W_x(dX)\,dx\,\mathbb P_\alpha(dQ).
\]
For a bounded closed set $B$ and $0\le T<\infty$, define $\mathsf{Vis}(B,T)=\{w:X(u)\in B\text{ for some }0\le u\le T\}$. For nonempty $B$ this is the zero set of
$X\mapsto\min_{0\le u\le T}\operatorname{dist}(X(u),B)$, continuous in
the uniform norm on $[0,T]$. The empty target has no visitors.
If $B\subseteq\overline B(z,R)$, then
\begin{equation}\label{def:eq:visitor}
 \mu(\mathsf{Vis}(B,T))
 \le \lambda\omega_d\Ee\left(R+\sup_{0\le u\le T}|W(u)|\right)^d
 \le C_{d,\lambda}(R+\sqrt T)^d.
\end{equation}
Indeed, for a fixed Brownian increment path the allowable initial points lie in a ball of the displayed enlarged radius. Integrate first over starting points, then over increment paths, using Brownian scaling and finiteness of maximal moments. We will also apply \eqref{def:eq:visitor} to unions of finitely many balls, by summing the bounds for the individual closed balls. This gives constants independent of their separation.

A depleted initial population has intensity $\lambda\rho(x)\,dx$, where $0\le\rho\le1$ and
\begin{equation}\label{def:eq:initialD}
 D(\rho):=\lambda\int_{\R^d}(1-\rho(x))\,dx<\infty.
\end{equation}
Its marked trajectory intensity is $\mu^\rho(dw)=\rho(X(0))\mu(dw)$. The domination by $\mu$ and the no-removal comparison ensure a complete locally finite SIR history from a finite root set. These are the physical inputs in the accessibility results. Neither a lower bound on $\rho$ nor a bound on the diameter of the root set is assumed in the accessibility statements.

\section{Records and the finite-history law}\label{def:sec:filtrations}\label{def:sec:history}
At a closed horizon $t$, keep the time, the separately tagged root packet, and the
finite counting measure $\sum_{i:\,b_i\le t}\delta_{(b_i,w_i)}$ over discovered
ambient labels. This is the enriched record $h_t$, with field $\cH_t$.
Deleting tags born after $s$ gives the earlier enriched observation
$r_{s,t}h_t=h_s$, with $r_{u,s}r_{s,t}=r_{u,t}$. In the direct elapsed record
$h_t^0$ freeze each discovered path at $t$ and keep its potential marks up to
and including $t$, also those before infection and after removal. Its field
is $\cF_t$. For a prescribed finite root vector keep every root tag separately.
The key of an ambient label is its initial position, almost surely distinct
for the physical Poisson input. Root tags are disjoint from ambient keys even
at coincident positions. Sort the finite live keys in a fixed Borel order.
Neither record reports an ordinal among undiscovered particles. For
example the rank of a discovered point by distance from a remote center
would reveal the number of unused points closer to that center after
subtracting the discovered ones. A positive-intensity untested part of
that ball still has a random Poisson count under the exterior kernel.

The full driver filtration $\mathcal D_t$ knows the initial configuration,
all drivers up to $t$ and, in a thinning construction, the initial eligibility
coins. Computing causal births up to $t$ makes $\cF_t\subseteq\mathcal D_t$.
We also have $\cF_t\subseteq\cH_t$. An infective's whole future path is
already in $\cH_t$. Section~\ref{C:sec:clock} uses a fourth observation
of a different, coupled experiment. Work on raw Borel record spaces for
comparisons and complete finite-horizon fields by common null sets where
needed. On a single physical law we use its completed direct chronology.

Write $[b_i,d_i)$ for the interval ending at the first potential mark
\emph{strictly} after infection. The tested packet set is
\begin{equation}\label{def:eq:Vdef}
 \cV_t(h)=\{w:\exists i,\ u\in[b_i,d_i)\cap[0,t],\
                      |X_w(u)-X_i(u)|\le r\}.
\end{equation}
A minimum over $[b_i,t\wedge(d_i-1/l)]$ on its nonempty part tests closed
contact, and the union over $l$ gives the half-open upper endpoint (for
$d_i=\infty$ use $t$). This tests grazing contacts and the observation
endpoint. Births and removals on a finite input are Borel by compact path
minima, next-mark evaluations and finite least contact closure at each
birth. The resulting graph of \eqref{def:eq:Vdef} is measurable and depends
only on $h_t^0$. Countable exhaustion by deterministic bounded balls and
\eqref{def:eq:visitor} give finite homogeneous tested mass at every finite
cut of a locally finite history.

\begin{lemma}[Enriched history and unused packets]\label{H:lem:history}\label{def:thm:history}
Let $\mu$ be a diffuse sigma-finite reference intensity on the standard Borel
packet space. Let $f\ge0$ be deterministic, measurable and finite $\mu$-a.e.,
and $\nu=f\mu$. Take one root at the origin with a separately sampled independent driver of fixed
law. Assume a measurable faithful occurrence representation of the Poisson
input, and a measurable causal solver, consistent with the finite-input
contact and removal rules, complete with finite rooted transmission ancestries
and finitely many births on every bounded horizon almost surely at $\nu$.
Use the same solver on all finite tuples in compared experiments. Given the
root $o$, write $h=h_t(o,\mathbf w)$ for the finite solver on an inserted
tuple and $A_t$ for the event that every inserted packet is born by $t$.
Let $U_t$ be the counting measure of original, unshifted, unused packets.
For nonnegative measurable $g,b$ and each deterministic $t\ge0$,
\begin{align}
 \Ee_\nu[g(h_t)b(U_t)\mid o]
 &=\sum_{j=0}^\infty \frac{1}{j!}\int_{E^j} g(h)\1_{A_t}
       e^{-\nu(\cV_t(h))}\,K_{t,h}b
       \prod_{\ell=1}^j f(w_\ell)\,\mu^{\otimes j}(d\mathbf w),
       \label{H:eq:hist}\\
 K_{t,h}&=\Law(\PPP(\nu|_{\cV_t(h)^c})).\notag
\end{align}
The conditional identity holds for root-law almost every $o$. Read the
formula first with bounded tests, then by truncation, with $e^{-\infty}=0$.
\end{lemma}
\begin{proof}
Condition on the root. Every discovery lies in the tested set at its birth.
Deleting the undiscovered packets preserves every
birth through $t$ by finite ancestry and uses the same removal clocks.
Conversely, when the finite solver reaches all inserted packets, the first
edge to any other packet, including an edge of an equal-time cascade,
must enter $\cV_t(h)$. Before this first exit, the restricted and full
histories agree by the finite chronological rules. Thus the inserted tuple is exactly the discovery
set iff $A_t$ holds and the remaining input misses $\cV_t(h)$.
In particular the birth tags are those of the common finite solver.

Use the factorial Mecke calculation of \cite[Appendix~A, (A.5) and
Remark~A.4]{LastPeccatiYogeshwaran} on these tuples. Exceptional inputs
of the original solver contribute zero also under factorial sampling, by
Mecke. The $j!$ orders give the same tagged history. For fixed insertions
the measurable tested set has void probability $e^{-\nu(\cV_t(h))}$,
independently of its Poisson exterior of law $K_{t,h}$, giving
\eqref{H:eq:hist} also for $j=0$. Infinite tested mass gives zero void
probability. Restriction of a fresh Poisson measure to the measurable
exterior gives a measurable kernel. Sum over the a.s.\ finite discoveries
and truncate the tests.
\end{proof}

Appendix~\ref{H:app:coordinates} gives the change of packet coordinates, including the mark at zero for enriched weights. The following restart uses the physical initial-position tilt.

\begin{theorem}[Physical disintegration at a finite stop]\label{def:prop:remainder}
Start from any prescribed finite vector of fresh physical roots, with
independent drivers, and a Poisson bath of intensity
$\nu=\rho(X(0))\mu_\lambda$, $0\le\rho\le1$ measurable. For the restart law
positive dimension, positive range and a strictly subcritical dominating
density suffice, also at zero removal rate. Let $\sigma$ be an a.s.-finite
nonnegative stopping time of the completed direct elapsed history.
Write $h=h_\sigma^0$ and $V=\cV_\sigma(h)$. On the stratum with $k$ live
keys, let $L_\sigma$ list their forward increments and their full
strictly positive relative-time potential-mark streams in persistent key
order. For each stopped event $B$, let $m_B$ be the law of $h$ restricted
to $B\cap\{J_\sigma=k\}$, with its original mass. The stop may in
particular be decided by a measurable projection of the elapsed record;
the conditioning variable $h$ here still retains the physical keys and tubes. With $D^+$ the product of
Wiener increments and a positive-time rate-$\alpha$ Poisson stream, the
joint measure of $(h,L_\sigma,U_\sigma)$ on this restriction is
\[
 m_B(dh)\,(D^+)^{\otimes k}(d\ell)\,
        \Law(\PPP(\nu|_{V^c}))(dU).
\]
Shifting the unused packets to $\sigma$ gives Poisson intensity
$\lambda\rho_h(y)\,dy\,D^+$ in endpoint and increment coordinates. A
jointly measurable version for a record of length $s$ is
\[
 \rho_h(y)=\Ee\!\left[\rho(y+B_s)\,
 \1_{\{u\mapsto y+B_{s-u},\ 0\le u\le s,\ \mathrm{avoids\ all\ recorded\ tubes}\}}\right],
\]
where $B$ is a standard Brownian motion starting from zero. The tested
intervals in this formula retain their original time orientation.
\begin{align}
 D(\rho_h)&=D(\rho)+\nu(V),\label{def:eq:generalD}\\
 D_t&:=D(\rho_{h_t^0})=\mu_\lambda(\cV_t)\qquad(\rho=1).\label{def:eq:deficitexact}
\end{align}
Finite initial deficit gives finite updated deficit, on one regular set at
all finite cuts. The empty product covers $k=0$. After extinction a past
tube may still contribute to depletion. With no initial roots there are
no births and $V=\varnothing$.
\end{theorem}
\begin{proof}
At deterministic $s$ fix all root packets in the Mecke proof and exclude
all of them from the factorial count. Under position thinning the finite
union of the homogeneous one-root SI cores covers the finite-root SIR
ancestries (use the suffix from the last initial root). Thus local finiteness
and uniqueness apply even to coincident initial positions. The exterior
conditional law given the whole discovered packets depends only on the
elapsed tubes. In $\mathcal D_s$ the live labels are past-selected. Partition
by their ordered indices in a private enumeration of initial positions.
Independent increments give law $(D^+)^{\otimes k}$ on each such past
selection. Now test the exterior law against a function of these futures
in the whole discovered record and condition down to $\cF_s$. This gives
the stated product on the original, unshifted packets. In particular, this
last step uses two conditional laws with different conditioning fields.

Here are details at a random cut. Localize first to $\sigma$ bounded and
round up to dyadic times $\sigma_j\downarrow\sigma$. On each grid slice,
a stopped multiplier is observable there, modulo completion. The truncated
true cut $\sigma\wedge s$ at a grid value $s$ is also observable there.
Choose Borel versions on the record for these variables, using countably
many slices. One can test the enriched record at the true cut by applying
the measurable earlier restriction to the enriched grid record at this
time on the slice. This permits an arbitrary bounded record test without
a continuity hypothesis on that test. Sum the deterministic-time
identities on the slices, keeping the exterior packet test at the grid
cut. On a regular sample the ever-born and live lists are constant on a
sufficiently short interval to the right of $\sigma$, including the cut
itself. Further, $\cV_{\sigma_j}\downarrow\cV_\sigma$: a contact approaching
from the right uses one of finitely many carriers and in the limit uses a
carrier live at $\sigma$, at closed spatial distance at most $r$. A carrier
removed at $\sigma$ cannot witness these later contacts.

For the actual exterior test use $\exp[-U_{\sigma_j}(\phi)]$ for bounded
nonnegative packet tests supported on bounded initial-position windows.
The unused label set stabilizes. For the independent exterior draw the
Laplace exponent integrates $(1-e^{-\phi})\1_{\cV_{\sigma_j}^c}$ against
$\nu$, and converges to its value at $\sigma$. These tests on an exhaustion
determine the unshifted counting measure. Bounded convergence and the
earlier restriction therefore give the exterior identity jointly with
the true stopped whole record, tested on every direct stopped event.
On the driver filtration the direct stop and the physical keys are
respectively a stop and a past selection: recover each earlier prefix
from elapsed drivers by the causal solver, with measurable versions on
the completed law. Independent increments at grid stops pass to $\sigma$
for a fixed finite list, by path continuity uniformly on compact intervals
and vague clock tests supported away from relative time zero. Equivalently
apply strong Markov to the joint drivers and partition by the selected
indices. A mark at the cut belongs to the past. Reading the selected
futures from the stopped whole record and then conditioning down gives the
joint product, now on each stopped-event restriction. Exhaust bounded stops
by $\{\sigma\le n\}$ and countably many live sizes. The equalities concern
versions for each specified stop. With initially empty roster, finite ancestry
rules out a first birth. The elapsed chronology is deterministic up to
completion and its finite stops are almost surely constant.

Finally disintegrate the spatially stationary Brownian intensity by its
endpoint at $s$. Reversibility gives the backward path in the formula for
$\rho_h$. Future increments and positive marks factor from this past
also at $s=0$. The graph of the avoidance test gives joint measurability.
Project the positive missing measure
$(\mu_\lambda-\nu)+\nu|_V$ under the endpoint map. Its total mass is
preserved, giving \eqref{def:eq:generalD} without subtracting two infinite
total masses. A bounded-horizon visitor estimate controls each finite
tube. A general deterministic weight on the whole future of a packet
need not preserve the independent forward driver law. Nor can an
enriched stop replace a direct one: choose time one if the root has no
mark in $(1,2]$, and time two otherwise. At the time-one cut its next
unit of clock is then known to be empty.
\end{proof}

\section{Affinity, intensity likelihood and depletion}
Stopped Poisson count and volume likelihoods appear in
\cite[(3)--(6)]{CQZ} and \cite[Proposition~2 and (9)]{ZuyevReport}, see
also \cite{Zuyev1999,PrivVolume}. Geometric-mean measures in filtered
experiments are studied in \cite[Section~5]{DSV}. Here the reference is
itself a physical experiment and the tested set is random under that law.

\begin{proposition}[Affinity on the enriched observation]\label{H:prop:history}\label{def:thm:hellinger}
Use the hypotheses of Lemma~\ref{H:lem:history} for each of the three
one-sided packet weights $f_1,f_2,f_*=\sqrt{f_1f_2}$, with the same
independent root law. In particular the required histories exist under
$f_*\mu$. A common strictly subcritical majorant on \emph{marked packets}
is sufficient in the physical setting. For
$I_t=\int_{\cV_t}(\sqrt{f_1}-\sqrt{f_2})^2\,d\mu$ the affinity of the
two enriched laws $P_1^{\rm enr},P_2^{\rm enr}$ is $\Ee_* e^{-I_t/2}$. Here $P_*^{\rm enr}$ is the enriched record law under the geometric-mean experiment and $\Ee_*$ denotes expectation in that experiment.
With $\TV(P,Q)=\sup_A|P(A)-Q(A)|$,
\begin{gather*}
 \TV(P_1^{\rm enr},P_2^{\rm enr})\le\min\{1,\sqrt{\Ee_* I_t}\},\\
 P_*^{\rm enr}(I_t>a)\le b\ \Longrightarrow\ \TV(P_1^{\rm enr},P_2^{\rm enr})\le\sqrt{a+2b}
 \quad(a,b\ge0).
\end{gather*}
Both variation bounds apply to every common measurable readout.
\end{proposition}
\begin{proof}
On each admissible unordered stratum the record recovers the root and
all inserted packets by forgetting the birth tags. The finite solver
reattaches those tags uniquely. Sorting only the finite tuple gives a Borel
inverse up to permutation. Push the common root law times
$\mu^{\otimes j}/j!$, restricted to admissible ordered tuples, to this
stratum and sum over $j\ge0$. Exhaust the packet space by finite-measure
sets and bound $j$ to see sigma-finiteness. By \eqref{H:eq:hist} the
density on this common base is
$p_i(h)=\exp[-\int_{\cV_t(h)}f_i\,d\mu]\prod_{w\ {\rm discovered}} f_i(w)$,
where the product excludes the root. Use finite versions off a $\mu$-null
set. The nonnegative identity $(f_1+f_2)/2=f_*+
(\sqrt{f_1}-\sqrt{f_2})^2/2$ gives
$\sqrt{p_1p_2}=p_*e^{-I_t/2}$, also for infinite void exponents and zero
weights. Integrate and use the unit mass of the third experiment.
Cauchy--Schwarz on $|\sqrt{p_1}-\sqrt{p_2}|(\sqrt{p_1}+\sqrt{p_2})/2$
gives $\TV\le\sqrt{1-\Aff^2}$. Jensen (or $1-e^{-x}\le x$) gives the
moment bound. On $\{I_t\le a\}$ the integrand is at least $e^{-a/2}$,
giving $1-\Aff^2\le a+2b$ when $b\le1$ and the bound is trivial otherwise.
Taking preimages proves contraction. On the enriched record base,
$P_1^{\rm enr}\ll P_2^{\rm enr}$ holds precisely when $p_1=0$ almost everywhere on
$\{p_2=0\}$. No such one-sided hypothesis enters the affinity. Equality of affinities here uses
observability of the density. For example at time zero the weights
$2\1_{\{\pm(X(1)-X(0))_1>0\}}$ give identical elapsed initial closures
but opposite signs on each enriched ambient discovery. Taking $2\lambda$
strictly subcritical supplies the common majorant.
\end{proof}

\begin{proposition}[Scalar likelihood on both histories]\label{def:lem:likelihood}
For the homogeneous one-root experiment and every $\theta\in\R$ with
$0<e^\theta\lambda<\lambda_c^{\rm G}(d,r)$, the likelihood of the changed
experiment through $t$ relative to the original, on either $\cH_t$ or
$\cF_t$, is
\[
 M_t(\theta)=\exp\{\theta n(t)-(e^\theta-1)D_t\}.
\]
It is a positive mean-one martingale in each chronology.
\end{proposition}
\begin{proof}
The density quotient on the common enriched space follows by counting the
ambient factors and scaling the tested intensity. For $s\le t$ every event
of $\cH_s$ lifts by $r_{s,t}$ in both experiments, so integrating $M_t$
or $M_s$ over that event gives its probability under the same changed
law. Taking the whole event gives mean one, including at zero, when both
the discovered count and the tested set can reflect a random cascade.
The count and tube mass are elapsed observations. Restriction of the
density and the tower property give
$\Ee[M_t\mid\cF_s]=\Ee[M_s\mid\cF_s]=M_s$. This argument works on
locally common completions and concerns finite observation horizons.
\end{proof}

\begin{theorem}[All-real-time discovery deviation]\label{def:thm:deficit}\label{def:cor:volume}
In the positive-rate, homogeneous one-root model, for $0<\varepsilon<1$
there is $c_\varepsilon>0$ such that for every integer $m\ge1$,
\begin{equation}\label{H:eq:deficittail}
 \Pp\{\exists t\ge0:\ n(t)\ge m,\ |D_t/n(t)-1|\ge\varepsilon\}
 \le 4e^{-c_\varepsilon m}.
\end{equation}
Over all real times $D_t/n(t)\to1$ a.s.\ on survival. On the favorable
event supporting \eqref{def:eq:countinput}, $D_t\asymp t^d$ eventually
with deterministic constants.
\end{theorem}
\begin{proof}
On one regular set the completed count is right-locally constant, and
the increasing mass $D_t$ is right-continuous by the decreasing-tube
argument and finite visitor mass. The exact non-strict deviation event
is measurable in the completion. Indeed an upper deviation persists
to a rational time on the right before the count changes. A lower
deviation is already present at the last birth at or before $t$, with
the entire simultaneous cascade counted and a no larger tested mass.
These witnesses range over the rationals and a countable family of
measurable birth times in a faithful representation. Evaluation of the
record and its mass there is measurable. The time-zero root is included;
unborn slots may be sent to zero. This establishes exact measurability
separately from the tolerance loss used in the estimate.

Put $\delta=\varepsilon/2$. Choose small $v,u>0$ with $e^v\lambda$
strictly subcritical and $c_1=v-(e^v-1)(1-\delta)>0$,
$c_2=-u+(1-e^{-u})(1+\delta)>0$. A lower ratio violation at $\delta$
and count at least $m$ forces $M(v)\ge e^{c_1m}$, and an upper
violation forces $M(-u)\ge e^{c_2m}$. On any finite rational grid,
including zero, the nonnegative martingale maximal inequality bounds a
crossing of $a$ by $\Ee M_0/a=1/a$ \cite[Lemma~1]{HowardEtAl2020}.
Exhaust the nonnegative rationals. Right limits send every real
$\varepsilon$-violation to a rational $\delta$-violation without losing
the count threshold. The sum of the two bounds implies
\eqref{H:eq:deficittail} with $c_\varepsilon=\min(c_1,c_2)$.
No passage through the exact count $m$ is required. At a jump over $m$
the denominator is the actual completed count. The tested set is selected
by the epidemic: when there is no ambient discovery at zero its mass is
$\lambda|B(0,r)|$ while the discovered count is zero. Positive-rate
clocks give finite remaining lifetime to every member of a finite
infected set almost surely. Hence $n(t)\uparrow\infty$ on survival.
Sum the bound over integer $m$ at countably many tolerances, then use
\eqref{def:eq:countinput} for the last claim. In both conclusions $D_t$
is computed from the unconditioned physical kernel.
\end{proof}

\section{Poisson equivalence with finite deficit}\label{def:sec:equivalence}
We will use two elementary full-input comparisons. They hold on infinite space, without truncation in the future time horizon. Let $U\subset\R^d$ be a bounded measurable exclusion region. Write $P_0$ for the homogeneous susceptible marked Poisson law on $U^c$ with spatial intensity $\lambda\,dx$, and $P_\rho$ for its depleted version with $0\le\rho\le1$ on $U^c$. The mark laws and the independent root-packet laws are identical. Put $D=\lambda\int_{U^c}(1-\rho(x))\,dx<\infty$.

For deterministic packet intensities the supported likelihood and the order-two R\'enyi identity specialize from~\cite[Theorems~4--5]{Leskela}. Its Theorem~7 gives the fixed-intensity Hellinger formula. The tested region in the preceding history calculation depends on the observation.

\begin{lemma}[Finite-deficit change of measure]\label{def:lem:equiv}
The depleted law $P_\rho$ is absolutely continuous with respect to $P_0$. If $\rho>0$ almost everywhere on $U^c$, the two laws are mutually absolutely continuous. Moreover, for every event $A$ of the entire marked input,
\begin{equation}\label{def:eq:refill}
 P_\rho(A^c)\le e^D P_0(A^c).
\end{equation}
If $\rho\ge\epsilon>0$ almost everywhere on $U^c$, then
\begin{equation}\label{def:eq:inverseL2}
 P_\rho(A)\ge P_0(A)^2
 \exp\left\{-\lambda\int_{U^c}\frac{(1-\rho(x))^2}{\rho(x)}\,dx\right\}
 \ge P_0(A)^2 e^{-D/\epsilon}.
\end{equation}
The comparisons also apply to events of the entire physical epidemic induced by the input.
\end{lemma}
\begin{proof}
Let $\nu$ include the common marks on $U^c$. Both intensities are
sigma-finite and $\int(1-\sqrt\rho)^2\,d\nu\le D$. The supported
likelihood~\cite[Theorem~4, (IV.3)]{Leskela} reduces to
\begin{equation}\label{def:eq:posdensity}
 Z=\frac{dP_\rho}{dP_0}=e^D\prod_{x\in\Pi\cap U^c}\rho(x).
\end{equation}
A zero factor gives zero. Otherwise the log product converges:
$\sum(1-\rho(x))<\infty$ almost surely by Campbell, and
$-\log\rho\le2(1-\rho)$ for $\rho\ge1/2$. Thus $Z\le e^D$, and $Z>0$
almost surely if $\rho>0$ a.e. Under the floor $\rho\ge\epsilon$,
\cite[Theorem~5]{Leskela} at order two gives
\[
 \log\Ee_\rho[(dP_0/dP_\rho)^2]
 =\int(1-\rho)^2/\rho\,d\nu\le D/\epsilon .
\]
Apply Cauchy--Schwarz to $P_0(A)=\Ee_\rho[\ind_A\,dP_0/dP_\rho]$.
Common root laws cancel, and taking preimages under the solver gives the
physical event bounds.
\end{proof}

A positive-volume hole permits only the forward domination. For example,
the event of a point in that hole distinguishes the inputs. Even strict
positivity a.e.\ need not give a finite inverse second moment:
$\rho(x)=|x|^d$ on the unit ball and one outside makes the reverse
integral diverge at the origin. Distinct homogeneous intensities are
distinguished on the full input by empirical density in expanding cubes.
A finite observed tube cannot change that fact, even when the root dies
without a discovery. On extinction the \emph{terminal enriched record}
is already determined at an integer extinction cut (apart from the
deterministic passage of time), so local equivalence transfers on that
event by countable exhaustion. On survival the scalar log likelihood
divided by $n(t)$ tends to $\theta-(e^\theta-1)<0$ for $\theta\ne0$.
Thus finite-record likelihoods give no general terminal density on
survival.

\begin{theorem}[Refill of the entire physical future]\label{fut:thm:future}\label{fut:thm:squared}
Start the original epidemic with one root and a homogeneous bath. Let
$\sigma$ be as in Theorem~\ref{def:prop:remainder}. At its observed
ordered live positions compare the actual conditional future $P_h^{\rm phys}$ to
the law $P_h^{\rm fill}$ of fresh independent roots at those same positions and
a homogeneous bath. Record the live-root futures and the counting
measure of subsequent births with their birth and removal times, full forward position paths
and the restrictions of those paths to their infectious intervals. Birth times are relative to the cut. Put
$\nu_0(dy)=\lambda\,dy$, $D=D(\rho_h)$, and
\[
 J=\int(1-\rho_h+\rho_h\log\rho_h)\,d\nu_0,\qquad
 \chi=\int(1-\rho_h)^2\,d\nu_0
\]
with $0\log0=0$. For almost every record on each stopped-event and
live-count restriction, there is a coupling of the two entire futures
that agrees with probability at least $e^{-D}$. For every measurable
event $E$ of this future,
\begin{gather*}
 P_h^{\rm phys}(E)\le e^D P_h^{\rm fill}(E),\qquad
 \Ent(P_h^{\rm phys}\Vert P_h^{\rm fill})\le J\le\chi\le D,\\
 |P_h^{\rm phys}(E)-P_h^{\rm fill}(E)|\le\min\{1-e^{-D},\sqrt{\chi/2},1\}.
\end{gather*}
The kernel $P_h^{\rm phys}$ integrates against the original restricted record
marginal for joint record--future events, including the zero-live stratum.
\end{theorem}
\begin{proof}
On the common regular set, at every completed cut, give the observed live
seeds restart birth zero, retain the virgin labels and discard the previously
removed labels. Cutting each original post-cut ancestry at a live seed gives
finite restart ancestry. The rebased original history is contact-complete,
since each eligible post-cut contact is an original contact and the strictly
future clock convention preserves the infectious intervals of the live seeds.
Finite-horizon uniqueness with least simultaneous closure therefore
identifies both ledgers.
Integer exhaustion gives the entire future, with multiplicities. An empty
roster has no descendants. Finite-core stabilization on integer horizons
makes this solver measurable (use a fixed default off the regular inputs).
This same map applies to fresh roots and each measurable position thinning.
Theorem~\ref{def:prop:remainder} therefore gives each joint event $A$
mass $\int P_h^{\rm phys}(A_h)\,m_B(dh)$ on the original restriction.

Fix $h$, share the live drivers and add independent Poisson packets of
intensity $(1-\rho_h)\nu_0 D^+$ to the depleted input. Empty filler has
probability $e^{-D}$ and gives identical ledgers. Lemma~\ref{def:lem:equiv}
gives domination. On the two full marked inputs the relative entropy in
the depleted-to-filled direction is exactly $J$ by
\cite[Theorem~6, (V.2)]{Leskela}: the intensities are sigma-finite and the
common probability mark kernel integrates to one. Data processing bounds
the ledger entropy by $J$. With $0\log0=0$, $\log u\le u-1$ gives
$J\le\chi\le D$. The coupling and Pinsker's inequality give the stated
event bounds.
\end{proof}

\paragraph{The actual hit probability.}
At almost every stopped record $h$ in the preceding one-root experiment with $k(h)\ge1$, choose one live root $x$ measurably from $h$. All live roots start the actual future $A$. Let $B$ be the homogeneous one-root reference from $x$ at the original rate $\alpha$. For a fixed deterministic closed target $D$, let $H_A,H_B$ be their first infectious hits relative to the cut, taking $H_A=0$ if the recorded past already hit $D$.

On a reference hit use the selected simple transmitting route $\gamma=(i_0,\ldots,i_m)$ of Section~\ref{C:sec:core}, with root $i_0$ at $x$ and last route birth $\beta_*$. Taking the whole hit event in \eqref{C:eq:strong} gives, for every finite $T\ge0$,
\[
 P_h^{\rm phys}(H_A\le T)
 \ \ge\ \Ee_{\can,x}\!\left[\ind_{\{H_B\le T\}}e^{-\alpha\beta_*}W_h(\gamma)\right],
 \qquad W_h(\gamma)=\prod_{j=1}^m\rho_h(X_{i_j}(0)).
\]
The expectation uses the original homogeneous reference. The product pays for retaining the distinct nonroot labels at their restart positions. The exponential pays for clock control up to the last route birth. The empty product is one. On a nonhit set $\beta_*=0$ and $W_h=1$. The joint causal-event bound and the conditional clock argument are in Theorems~\ref{C:thm:c2} and~\ref{C:thm:c1}.

\section{Finite preparation and universality of asymptotic-event support}\label{def:sec:access}
\subsection{Admissible states and invariant events}
An admissible live state $\eta=(\mathbf x,\rho)$ consists of a finite nonempty infectious configuration $\mathbf x=(x_1,\ldots,x_j)$ and an independently sampled susceptible Poisson bath with the intensity in \eqref{def:eq:initialD}, together with fresh future Brownian motions and removal marks. Previously removed particles can be omitted. If there are initial contacts, the time-zero cascade is completed. Let $P_\eta$ denote the resulting physical law. For the canonical one-root homogeneous state write $P_{\rm can}$. Theorem~\ref{def:prop:remainder} puts the future law at every finite physical live record in this class.

We consider an event $F\subseteq\Surv$ described by the asymptotic physical trace and invariant under deleting a finite initial segment of the epidemic and under finite spatial translations. More precisely, on a live trajectory, after recentering the remaining epidemic at any finite time the event has the same truth value. Events determined by $(V_e^-,V_e^+)$ and by the physical inner and outer sets in Section~\ref{def:sec:shapes} have this property. To check it, the omitted initial trace is bounded; one point of the live state at the restart remains in the later cumulative trace, so the Hausdorff error from omitting the initial trace is bounded by a finite, history-dependent constant. A finite time shift changes the normalization by a factor tending to one, and finite spatial translations contribute $o(1)$. The eventual linear outer envelope makes these assertions valid in Hausdorff distance. Survival itself is preserved on a live restart.

Represent the event by Borel sets of the whole physical ledger at each
finite roster size, invariant under permutations of the roots. For
qualitative comparison it suffices that at each deterministic time, under
each admissible law, the event implies a nonempty live list and equals
the restarted event on that stratum almost surely. This also covers
events in absolute coordinates satisfying these properties. The centered
class above supplies the one-root translation invariance used for the
uniform bound. Random-cut invariance is specified separately below.

\subsection{Extract a set of finite reference configurations}
For distinct positions $\mathbf y=(y_1,\ldots,y_k)$ and $\zeta\ge0$, let $P_{\mathbf y}^{r+\zeta}$ be the epidemic started from those $k$ infectives with homogeneous susceptible intensity on the complement of
\[
 U_{\mathbf y}^{\zeta}=\bigcup_{i=1}^k B(y_i,r+\zeta).
\]
Boundaries of these balls have zero intensity. We refer to $P_{\mathbf y}^{r}$ as contact-free initialization. This notation does not condition on survival.

The continuation at time one uses the measurable kernel in the finite tuple of live positions. One obtains it by the finite-core solver and subcritical SI localization (a finite union for finitely many initial seeds), with the projected remainder for the elapsed record. More explicitly, use
a fixed homogeneous input with uniforms, mask its points by the profile
(or by the hole about the prescribed tuple), solve on finite cores, and
take the stabilized outputs on each integer horizon, assigning a fixed
value at failure. All these maps are jointly Borel in the tuple and
the packets. Integrating the event of the resulting ledger gives the
Borel probability function of the tuple used below.

\begin{lemma}[Positive-measure reference targets]\label{def:lem:targets}
If $P_\eta(F)>0$ for some admissible live state, then there are $k\ge1$, a bounded measurable set $A\subset(\R^d)^k$ of positive Lebesgue measure, and constants $q,\zeta,\delta>0$ such that the tuples in $A$ have mutual distances at least $\delta$ and
\begin{equation}\label{def:eq:targetpositive}
 P_{\mathbf y}^{r+\zeta}(F)\ge q\quad(\mathbf y\in A).
\end{equation}
The set $A$ can further be restricted to a product neighborhood of arbitrarily small fixed radius around one deterministic tuple, while retaining positive measure.
\end{lemma}
\begin{proof}
Observe the epidemic from $\eta$ at deterministic time one. On $F$ it is live. By local finiteness there is some integer $k$ such that $P_\eta(F, J_1=k)>0$. Choose a deterministic measurable ordering of the infectious positions on this event, denoting the tuple by $\mathbf y$. Its distribution restricted to $J_1=k$ is absolutely continuous with respect to $dk$-dimensional Lebesgue measure. Indeed, any null set of ordered $k$-tuples has zero expected count among the ambient Poisson positions at time one by factorial Mecke. In the presence of finitely many initial roots, decompose tuples according to the subset of root labels used: their time-one positions have a joint Gaussian density, independent of the ambient positions. The same zero expected count argument applies to mixed tuples. Hence selecting the infectious tuples, a measurable subcollection of those tuples, cannot give positive mass to a Lebesgue-null set.

At time one, the conditional susceptible law from Theorem~\ref{def:prop:remainder} has finite total deficit, takes values in $[0,1]$, and has zero intensity inside $U_{\mathbf y}^0$, since all time-one infection cascades are completed. Its restriction outside that union is absolutely continuous with respect to the homogeneous Poisson bath outside the union, by Lemma~\ref{def:lem:equiv}. The current infectious future drivers are the canonical independent ones. Since $F$ is restart invariant, a positive conditional probability of $F$ implies $P_{\mathbf y}^{r}(F)>0$. Taking expectations and using the positive probability with $J_1=k$ gives a positive-measure set of tuples with that property. Restrict to a bounded set and to mutual distances bounded below by some $\delta>0$ (distinctness holds almost surely by the same absolute-continuity argument). Then restrict to a subset where $P_{\mathbf y}^{r}(F)\ge q_0>0$, using the countable union of positive levels.

The extra volume when all exclusion radii are increased from $r$ to $r+\zeta$ is at most $k\omega_d((r+\zeta)^d-r^d)$, uniformly in the tuples. Couple the baths by erasing the atoms of that extra region. The full inputs, including their futures, agree if the erased population is empty, with failure probability at most $\lambda k\omega_d((r+\zeta)^d-r^d)$. Hence choose $\zeta>0$ sufficiently small that this is at most $q_0/2$. It follows that \eqref{def:eq:targetpositive} holds with $q=q_0/2$. Finally a countable cover by product neighborhoods of any specified positive radius contains one whose intersection with the set has positive Lebesgue measure. This proves the last assertion.
\end{proof}

\subsection{A finite steering construction with strictly positive final density}\label{def:subsec:steering}
The following is the main geometric ingredient of the support theorem. It is important to stop using a large fixed guarding ball before the final part of the preparation. Keeping that ball void until the end would make the final susceptible density zero in the whole ball and defeat the desired equivalence outside the smaller final contact neighborhoods.

The Brownian ingredients are the positive Gaussian transition density, the endpoint bridge decomposition and positive tube probability along polygonal paths; see~\cite[Chapter~1]{MortersPeres}. The guarding intervals, prescribed infections and release of the final exclusion region enter the preparation below.

\begin{lemma}[Steering into reference tuples]\label{def:lem:steer}
Let $A,k,q,\zeta$ be as in Lemma~\ref{def:lem:targets}. From every admissible live state $\eta$ there is a finite preparation event $E$ of strictly positive probability and a deterministic finite end time $T_0+2$ such that on $E$:
\begin{enumerate}[label=(\roman*)]
 \item Exactly $k$ infectives remain, whose tuple belongs to $A$ after a permutation of its observed key order.
 \item Conditional on the preparation record, the remaining susceptible population has intensity $\lambda\rho_{\mathrm{fin}}(x)\,dx$, where $\rho_{\mathrm{fin}}=0$ on $U_{\mathbf y}^{\zeta}$, $0<\rho_{\mathrm{fin}}\le1$ almost everywhere on its complement, and $D(\rho_{\mathrm{fin}})<\infty$.
 \item The future drivers of the $k$ infectives and the susceptible Poisson bath are fresh and independent under this conditional law.
\end{enumerate}
The event $E$ can be chosen using only trajectory prefixes and marks through the finite preparation time, together with Poisson void tests of those prefixes. Its probability need not be uniform over unbounded state classes.
\end{lemma}
\begin{proof}
We give the preparation explicitly. By the last assertion of Lemma~\ref{def:lem:targets}, choose a deterministic tuple $\mathbf z=(z_1,\ldots,z_k)$ of mutually separated positions and a product neighborhood of radius $\gamma$ around it meeting $A$ in a positive-measure set $A_0$. Take $\gamma>0$ smaller than both $\zeta/8$ and a fixed fraction of the reference separation; shrinking the neighborhood if necessary preserves positive measure by a countable cover. We henceforth use $A_0$. Choose $M>1$ so large that the balls $B(Mz_i,r+2\gamma)$ are pairwise disjoint with strict gaps (if $k=1$, no separation constraint is needed).

\paragraph{Early phase: produce the $k$ infectives.} Pick one initial infective, require it to survive, and require all other initial infectives to follow bounded tubes and be removed before time one. Since $\rho$ has finite deficit in infinite space, for each of the $k-1$ additional particles we can choose a bounded set of initial positions, the sets pairwise disjoint, on which $\int\rho(x)\,dx>0$. They may be chosen far from the initial roots. Intersect each with a sufficiently small starting ball of positive retained mass to fix a tube with uniform slack at its starting end. To see this directly, $\lambda\int_{B(0,R)}\rho\ge\lambda|B(0,R)|-D(\rho)\to\infty$; nonatomicity permits a finite number of disjoint bounded positive-measure pieces. If $k=1$, omit the selection of additional particles.

Require one particle from each such set to follow a prescribed bounded Brownian tube, approaching the distinguished survivor at distance less than $r$ by time two (choose the meeting deviations less than $r/4$). Require all selected particles to have no potential removal mark through the final time. Earlier infections of these selected labels cause no difficulty: they remain infectious after any earlier infection, since their whole preparation interval is mark-free. By a deterministic time $T_0$ (one may use $T_0=4$), prescribe motions bringing the chosen $k$ particles near $Mz_1,\ldots,Mz_k$. The initial roots to be removed remain confined until their removals. Choose a large fixed ball $B_{\rm early}$ containing every such prescribed tube for this early phase, together with its contact neighborhoods.

\paragraph{Holding and contraction phases.} During $[T_0,T_0+1]$ require the chosen $k$ carriers to remain within $\gamma$ of the expanded positions $Mz_i$. During $[T_0+1,T_0+2]$ require their positions to remain within $\gamma$ of the paths $c(u)z_i$, where $c$ is a fixed continuous linear function decreasing from $M$ to $1$. Require their final tuple $\mathbf y$ to lie in $A_0$. All these tube and endpoint constraints are finite-prefix Brownian events; they have positive probability and the joint endpoint law on the chosen product neighborhood has a positive Lebesgue density there. For the latter assertion, Brownian transition densities are strictly positive, and conditional Brownian bridges to each endpoint in the open neighborhood have strictly positive probabilities of following the prescribed tubes with their given endpoints. One may use slightly smaller endpoint neighborhoods first, or tube radii with strict slack throughout. Choose the neighborhood radius less than half the tube radius if necessary; in the geometric argument below the radius $\gamma$ may be read as the common upper bound on the endpoint and path deviations, still $\gamma<\zeta/8$. By choosing reference tuples from a sufficiently fine cover, these inequalities are compatible. The same bridge argument integrated against the positive initial susceptible intensities gives a positive conditional endpoint density for the selected ambient particles. Independence gives positivity for the joint tuple to belong to the positive-measure set $A_0$.

\paragraph{The finite guard void.} Define a deterministic trajectory test set $\mathcal U$ as the union of the following visitor sets:
\begin{enumerate}[label=(\alph*)]
 \item trajectories entering $B_{\rm early}$ during $[0,T_0]$;
 \item trajectories entering any expanded ball $B(Mz_i,r+2\gamma)$ during $[T_0,T_0+1]$;
 \item trajectories entering any moving ball $B(c(u)z_i,r+2\gamma)$ during $[T_0+1,T_0+2]$.
\end{enumerate}
Use closed balls for the guards, with margins in all carrier tubes.
For a continuous center on a closed time window, membership is tested by the
minimum distance between the two paths on that window. Each such guard is
contained in a closed enclosing ball through the final time, so
\eqref{def:eq:visitor} bounds its intensity. Each selected ambient trajectory class described above belongs to $\mathcal U$, and the classes are disjoint by their initial sets. They have positive $\mu^\rho$-intensity by the tube and mark conditions. Require exactly one atom from each class and no other atom in $\mathcal U$. For fixed choices of the deterministic classes $C_i$, the probability is
\[
 \exp\{-\mu^\rho(\mathcal U)\}\prod_{i=1}^{k-1}\mu^\rho(C_i)>0.
\]
(The empty product is one.) The conditional selected packets are independent packets with their restricted distributions, independent of the residual Poisson process on $\mathcal U^c$. Impose the root-packet constraints and the joint endpoint condition in $A_0$; the latter depends only on the selected and root packets and has positive probability by the preceding argument. The prescribed guards contain all possible contact neighborhoods of the actual infectives. Thus no unselected label is infected during preparation. At time $T_0+2$ the residual unselected population is a Poisson restriction to $\mathcal U^c$, with the original intensity $\mu^\rho$.

\paragraph{Show strict positivity outside the final contact exclusion.} Fix a realized tuple $\mathbf y\in A_0$ and $y\notin U_{\mathbf y}^{\zeta}$. A prospective susceptible trajectory arriving at $y$ can avoid the deterministic guards. During the backward contraction interval choose a path following $c(u)y$. Its distance to the deterministic guard center $c(u)z_i$ is at least
\[
 c(u)|y-z_i|\ \ge\ c(u)(|y-y_i|-|y_i-z_i|)
 \ \ge\ r+\zeta-\gamma>r+2\gamma.
\]
Hence this segment has a positive avoidance margin. At its earlier endpoint $My$, it is outside all the expanded guard balls. The complement of finitely many mutually disjoint closed balls in $\R^d$, $d\ge2$, is path-connected. For completeness, a polygonal segment toward a remote point can be detoured around each encountered ball along a slightly enlarged sphere; the enlargement radii can be made small enough that the detours meet no other ball. Thus there is a continuous path, with strict positive distance from the guard balls, from $My$ to any chosen sufficiently remote point. Choose a remote bounded ball disjoint from $B_{\rm early}$ and from the expanded guards on which $\int\rho>0$. Such a ball exists because $D(\rho)<\infty$. During the backward holding interval connect to a point of that remote ball along the avoiding path, and during the remaining backward early phase stay within the remote ball. We can do this with endpoint at any interior point of the remote ball, since the remote ball can be chosen with strict margins. Time intervals of length one impose no deterministic speed constraint on a Brownian tube of positive probability.

The Brownian bridge law between the two specified endpoints over a finite time has full support on continuous paths connecting them. The chosen path has positive distance from the finitely many guards on their corresponding closed time intervals. Therefore the probability of its avoidance under that bridge is positive. If $T_f=T_0+2$, the intensity of residual time-$T_f$ positions has density
\begin{equation}\label{def:eq:avoidkernel}
 \lambda\rho'(y)=\lambda\int_{\R^d}\rho(x)p_{T_f}(x,y)
           \mathbb P_{x,y}^{T_f}(\text{avoid the prefix tests }\mathcal U)\,dx,
\end{equation}
where $p_{T_f}$ is the heat kernel and $\mathbb P_{x,y}^{T_f}$ is the Brownian bridge law. The integrand is positive on the positive-$\rho$ subset of the chosen remote ball. Thus $\rho'(y)>0$ for almost every $y\notin U_{\mathbf y}^{\zeta}$. Also $\rho'\le1$ and $D(\rho')\le D(\rho)+\mu(\mathcal U)<\infty$, by the projection calculation \eqref{def:eq:generalD}.

\paragraph{Pass to the physical observation.}
On the guarded sample every born label has finite ancestry. At a first
edge leaving the selected labels its susceptible endpoint would be in
the guard, contradicting the void. Every recruited label is born by
its meeting with the surviving root even if already acquired earlier.
The scheduled removals and the mark-free intervals identify the terminal
live keys with exactly the selected roster. Distinct initial ambient
positions allow a permutation from class order to the physical key
order. Root permutation preserves the fresh physical law and the event.

The guard void involved hidden susceptible data. To obtain an event of
the \emph{elapsed record}, retain just the following consequences: the
live size and a permutation of its tuple in $A_0$, together with the
containment of each recorded infectious contact neighborhood in the
prescribed guards on each phase. These conditions are Borel by finite
prefix tests, or one may retain the stricter path tube and mark tests
on the finite discovered roster. They have positive probability since
the guarded event implies them. For every such record the actual
conditional profile $\rho_h$ from Theorem~\ref{def:prop:remainder}
dominates $\rho'$ in \eqref{def:eq:avoidkernel}: trajectories missing
the deterministic guards miss all observed tests. Its deficit is at most
$D(\rho)+\mu(\mathcal U)$. This comparison does not condition the direct
chronology on an unreported void.

Finally observe the absence of residual endpoints in the enlarged
closed set $U=U_{\mathbf y}^{\zeta}$. Given $h$, the exact weight of
this event is $\exp[-\lambda\int_U\rho_h(y)\,dy]$, at least
$\exp[-\lambda k\omega_d(r+\zeta)^d]$. In joint tests this factor
multiplies the elapsed marginal. Independent Poisson restrictions leave
the exterior marked bath with profile $\rho_{\rm fin}=\1_{U^c}\rho_h$,
and all $k$ live future drivers retain their independent product law.
The additional deficit is at most $\lambda k\omega_d(r+\zeta)^d$.
This proves the assertion on the original stratum, with the terminal
void as the only extra observation beyond its physical record.
\end{proof}

\begin{theorem}[Universality of asymptotic survival events]\label{def:thm:universality}
For any two admissible finite live states $\eta,\eta'$, and any measurable restart- and translation-invariant event $F\subseteq\Surv$ as above,
\begin{equation}\label{def:eq:universality}
 P_\eta(F)>0\quad\Longleftrightarrow\quad P_{\eta'}(F)>0.
\end{equation}
In particular the subprobability laws of the physical asymptotic envelope pair, or the sequence $(V_e^-,V_e^+)_{e\in\mathcal E}$ for any countable direction set $\mathcal E$, restricted to survival, have the same null sets for all admissible finite live initializations. When survival has positive probability, their conditional laws given survival are mutually absolutely continuous.
\end{theorem}
\begin{proof}
Assume $P_\eta(F)>0$ and apply Lemma~\ref{def:lem:targets} to obtain $A,k,q,\zeta$. Starting instead from $\eta'$, carry out Lemma~\ref{def:lem:steer}. On its positive-probability finite preparation, the $k$ final infectives have tuple $\mathbf y\in A$ and independent fresh futures. The residual susceptible bath has zero intensity on $U_{\mathbf y}^{\zeta}$, strictly positive relative density on its complement and finite deficit there. By Lemma~\ref{def:lem:equiv}, its marked input law is equivalent to that of $P_{\mathbf y}^{r+\zeta}$; equivalence also holds with the common independent future root packets. The latter law gives $F$ probability at least $q>0$. Thus the conditional probability of the restarted event under the prepared actual law is strictly positive. Since the preparation has positive probability and $F$ is invariant under this finite restart, integration gives $P_{\eta'}(F)>0$. Interchanging the two initial states proves \eqref{def:eq:universality}. For the envelope pair the Borel readout uses the closed-set hit-or-miss field
and the two distance limits in Section~\ref{def:sec:shapes}. On deleting
a finite live prefix the remaining trace contains a live restart point,
so restoring the bounded past changes Hausdorff distance by a bounded
amount. For speeds, $h_e(t)$ is nondecreasing. If it stays negative,
any point of the initial trace bounds it below and $h_e(t)/t\to0$;
otherwise it eventually agrees with its positive part. The SI bound
makes both signed real limits finite. Squeezing between integer times
gives the same liminf and limsup, even across cascades, and the bounded
prefix and finite translation do not change them. These statements
apply to every prescribed countable family of direction vectors,
including nonunit ones by homogeneity. Test any Borel subset of the
product of the two closed-set spaces, or of the countable product of
real speed pairs. Apply the event comparison to its preimage intersected with survival to obtain equivalence of the indicated subprobability laws. Explicitly, for either
joint readout $S$ and each Borel $B$ in its product space,
$P_\eta(\Surv,S\in B)=0$ if and only if $P_{\eta'}(\Surv,S\in B)=0$. Division by the positive survival probabilities preserves mutual absolute continuity.
\end{proof}

\begin{remark}[Scope of the support comparison]\label{def:rem:notzeroone}
The preparation probability may depend on $\eta$. Equivalence of the infinite-time input laws on a prepared state is not a regeneration of the original entire epidemic. Theorem~\ref{def:thm:universality} states equality of null events, not equality of distributions of the limiting statistics. In particular it does not establish a zero--one law for them.
\end{remark}

\section{Uniform accessibility on bounded global state classes}\label{def:sec:uniform}
The qualitative theorem cannot immediately give a zero--one law: an event can have strictly positive probability from every finite live state, while its posterior probability converges to zero along a particular surviving history. In this section we prove a quantitative minorization on a specified class of finite states. Its limitation will follow from the divergence theorem in Section~\ref{def:sec:recurrence}.

For $K\ge1$ and $D_0<\infty$ set
\[
 \mathfrak S(K,D_0)=\{\eta=(\mathbf x,\rho):
             1\le |\mathbf x|\le K,\ D(\rho)\le D_0\}.
\]
There is no restriction on the mutual distances of the infectious positions in this class.

\begin{theorem}[Uniform entire-future accessibility]\label{def:thm:uniform}
Let $F\subseteq\Surv$ be a measurable asymptotic event of the kind in Theorem~\ref{def:thm:universality}, with $P_{\rm can}(F)>0$. For every finite $K,D_0$ there is $q_F(K,D_0)>0$ such that
\begin{equation}\label{def:eq:uniformaccess}
 \inf_{\eta\in\mathfrak S(K,D_0)}P_\eta(F)\ge q_F(K,D_0).
\end{equation}
\end{theorem}
\begin{proof}
Translate the distinguished survivor's initial position to the origin; the invariance of $F$ permits this translation. Write $x_1=0,x_2,\ldots,x_j$ for the original infectious positions, $1\le j\le K$. We use a two-unit preparation followed by a fixed exclusion around the sole surviving infective.

\paragraph{Step 1: uniform probability of a one-root state.} Require the first infective to remain in $B(0,1)$ during $[0,2]$ and survive through time two. For each other infective require its Brownian path to remain in $B(x_i,1)$ during $[0,2]$ and require its removal by time one. All these requirements have a joint probability at least $a_\alpha^K$ for some $a_\alpha\in(0,1)$: the Brownian confinement probabilities for one and two units and the exponential survival and removal probabilities are fixed positive numbers. The root packets are independent. Require also that no initially susceptible trajectory enter
\begin{align*}
 &\bigcup_{i=1}^j \overline B(x_i,r+1) \quad\text{during }[0,1],\\
 &\overline B(0,r+1) \quad\text{during }[1,2].
\end{align*}
Let $\mathcal U$ denote this deterministic trajectory test set. Its intensity is at most $C_1K$ by the union visitor bound \eqref{def:eq:visitor}, regardless of the mutual separation of the initial roots. Thus the void costs at most the factor $e^{-C_1K}$ in the lower bound. The resulting event has exactly one infective at time two, at a position $x_*$ satisfying $|x_*|\le1$. It involves no additional infection births, and its probability is at least $a_\alpha^K e^{-C_1K}$.

Fix $R_*=r+4$. Require additionally that no residual susceptible particle be in $B(x_*,R_*)$ at time two. Conditional on the preceding preparation this void costs at most a further factor $e^{-\lambda\omega_d R_*^d}$ in the lower bound. By Theorem~\ref{def:prop:remainder} or directly by Poisson restriction and projection, the resulting conditional susceptible profile $\widetilde\rho$ satisfies
\begin{equation}\label{def:eq:Dprepared}
 D(\widetilde\rho)\le D_0+C_1K+\lambda\omega_d R_*^d=:D_1,
\end{equation}
and it is zero inside the final exclusion ball. Future root and susceptible packets are fresh and independent. The remaining issue is to obtain a density lower bound outside the exclusion ball, uniform in the initial root positions and initial density profile.

\paragraph{Step 2: uniform lower density outside the final exclusion.} Choose $R_D\ge1$ sufficiently large that $\lambda\omega_d R_D^d>D_0+1$. For every $z\in\R^d$,
\begin{equation}\label{def:eq:massanyball}
 \int_{B(z,R_D)}\rho(x)\,dx\ge \omega_d R_D^d-D_0/\lambda>0.
\end{equation}
The lower bound is independent of $z$ and of $\rho$ in the state class.

Fix any final position $y\notin B(x_*,R_*)$, so $|y|\ge r+3$. We work in backward time from time two. During the first backward unit only $\overline B(0,r+1)$ must be avoided. During the second backward unit all the guards $\overline B(x_i,r+1)$ must be avoided. Put
\[
 R_c=r+1+2R_D+2,\qquad L_c=2KR_c+2,
 \qquad u_y=y/|y|.
\]
Along the segment $\{y+\ell u_y:0\le\ell\le L_c\}$, any given closed ball $\overline B(x_i,R_c)$ excludes a parameter interval of length at most $2R_c$. The total length excluded by all $j\le K$ balls is at most $2KR_c<L_c$. Consequently there exists $z=y+\ell u_y$ on this outward segment with $|z-x_i|>R_c$ for every $i$. In particular $B(z,R_D+1)$ stays outside all original guards with strict positive margins. The segment from $y$ to $z$ also stays at distance at least $2$ from the survivor guard $\overline B(0,r+1)$.

We give a uniform Brownian lower bound for following this construction. For a Brownian motion started at $y$, the first unit endpoint density on $B(z,1/4)$ is bounded below by a positive constant depending only on $L_c,d$. Given an endpoint in this ball, a Brownian bridge remains within $1/4$ of the corresponding linear segment with a strictly positive probability independent of the endpoints (subtract the linear interpolation and use the centered unit Brownian bridge). On this event the first unit path avoids $\overline B(0,r+1)$. Thus its killed transition density at any $z'\in B(z,1/4)$ is bounded below by a constant $c_a(K,D_0)>0$.

During the second unit, from $z'\in B(z,1/4)$ to any $x\in B(z,R_D)$, the ordinary heat kernel has a positive lower bound depending on $R_D,d$. The bridge around the straight segment has a fixed positive probability of staying within $1/2$ of that segment. Such a path stays in $B(z,R_D+1)$ and avoids every guard. The second killed transition density is therefore bounded below by $c_b(D_0)>0$ for those endpoints. Multiplying these densities and integrating over $z'\in B(z,1/4)$ gives a uniform positive lower bound $c_*(K,D_0)$ for the two-unit backward avoidance kernel on $B(z,R_D)$.

The unconditioned homogeneous time reversal of Brownian trajectories is ordinary Brownian motion with Lebesgue initial-position marginal at the reversed time. Hence the density after our deterministic guard void, before imposing the final exclusion, is
\[
 \rho'(y)=\Ee_y\big[\rho(Y(2))\ind_{\{Y\text{ avoids the reversed guards}\}}\big].
\]
The preceding killed-kernel bound and \eqref{def:eq:massanyball} give
\[
 \rho'(y)\ge c_*(K,D_0)\int_{B(z,R_D)}\rho(x)\,dx
 \ge \epsilon(K,D_0)>0.
\]
We can decrease $\epsilon$ to be at most one. Conditioning on the extra time-two void in $B(x_*,R_*)$ leaves the intensity unchanged outside the exclusion. Consequently
\begin{equation}\label{def:eq:preparedpositive}
 \widetilde\rho(y)\ge\epsilon(K,D_0)
 \qquad\text{for a.e. }y\notin B(x_*,R_*).
\end{equation}
On the original no-birth record the actual tested tubes lie inside
these guards. The zero-discovery term of the history expansion has
void weight at least $e^{-C_1K}$ on the prescribed root paths. Thus the
same lower occurrence bound holds on the elapsed one-live stratum.
Its profile before the terminal mask dominates the guarded kernel
pointwise; its deficit is bounded by the initial deficit plus the
guard cost. Applying the exact record-dependent terminal void gives
\eqref{def:eq:Dprepared} and \eqref{def:eq:preparedpositive} for this
physical preparation as well. The proof was uniform in the root positions, the selected endpoint $x_*$ in its allowed ball, and the initial depleted profile.

\paragraph{Step 3: entire-future likelihood comparison.} Let $P^{R_*}$ be the canonical one-root law with initial susceptible bath homogeneous outside a radius-$R_*$ exclusion about its root. This is an admissible finite-deficit state. By Theorem~\ref{def:thm:universality}, $p_F:=P^{R_*}(F)>0$. This use of qualitative accessibility is essential: merely conditioning the canonical homogeneous law on a fixed initial void gives a one-sided absolute-continuity statement and does not by itself prove positivity of $p_F$.

Conditional on the prepared state, the root future law agrees with the canonical one and the outside-exclusion density satisfies \eqref{def:eq:Dprepared}--\eqref{def:eq:preparedpositive}. Apply \eqref{def:eq:inverseL2} to the entire-future event $F$, translated to the current root and time. It yields
\[
 P_{\widetilde\rho}(F)\ge p_F^2 e^{-D_1/\epsilon(K,D_0)}.
\]
This is a uniform lower bound. Multiply by the probability of the preparation from Step 1 and use finite-restart invariance. One possible value in \eqref{def:eq:uniformaccess} is
\begin{equation}\label{def:eq:explicitq}
 q_F(K,D_0)=a_\alpha^K e^{-C_1K-\lambda\omega_dR_*^d}
              p_F^2 e^{-D_1/\epsilon(K,D_0)}>0.
\end{equation}
No effort is made to optimize the constants. The assertion is uniform positivity for fixed $K,D_0$, not useful large-$K,D_0$ asymptotics.
\end{proof}

\section{A limitation of whole-state recurrence}\label{def:sec:recurrence}

\begin{theorem}[Divergence of the infectious population, companion result]\label{def:thm:divergence}
For the original homogeneous one-root epidemic on survival, almost surely
$J_t\to\infty$ over real times.
\end{theorem}
\begin{proof}
By \cite[Lemma~16.2]{def:Main}, the companion
proof gives a fixed conditional chance of extinction within one time unit
whenever $1\le J_t\le K$: clear potential susceptible visitors to the
confined live paths and remove all these roots. Successive separated
visits therefore have a geometric failure bound. Apply this for each
integer $K$.
\end{proof}
\subsection{Posterior at an unordered sequence of stops}
Assume the whole physical ledger determines the event $F$ through the
direct chronology up to an original-law null set. For an admissible
finite nonempty initial state assume on one full-measure set that, at
\emph{every} finite cut, the indicator equals its live continuation
indicator, defined to be zero on the empty stratum. A statement almost
surely at each deterministic time alone would not permit substitution
of a random time. These hypotheses hold for the trace events above.

\begin{proposition}[Original stopped posterior]\label{thm:posterior}
For each prescribed a.s.-finite physical stop, there is a version
\begin{equation}\label{def:eq:posterior}
 p_\sigma=\Pp(F\mid\cF_\sigma)=
 \begin{cases}P_{(\mathbf x(h),\rho_h)}(F),&J_\sigma>0,\\
 0,&J_\sigma=0.\end{cases}
\end{equation}
If $P_{\rm can}(F)>0$, then $p_\sigma>0$ exactly on the live stratum
up to null sets. There $p_\sigma\ge q_F(K,D_0)$ whenever the stopped
state belongs to $\mathfrak S(K,D_0)$.
\end{proposition}
\begin{proof}
The stopped forward observation is measurable in its completed stopped
field. For example on $\{\sigma\le t\}$ reconstruct it by restricting
the observation at $t$ to $\sigma\wedge t$; the truncated time is
measurable there up to completion. The tuple and masked profile are
record readouts. The finite-core construction gives measurable restart
probabilities in these parameters by integration against fresh inputs.
For each stopped event $B$ apply Theorem~\ref{def:prop:remainder} on $B\cap\{J_\sigma=k\}$ with its original restricted record marginal. The cut identification in Theorem~\ref{fut:thm:future} extends to this position-thinned finite-root input by the same finite-ancestry argument. Integrating the continuation indicator against that kernel and summing the strata gives the defining integrals of \eqref{def:eq:posterior}. Positivity and
minorization follow from Theorems~\ref{def:thm:universality}
and~\ref{def:thm:uniform}.
\end{proof}

\begin{proposition}[Recurrence criterion]\label{def:prop:criterion}
Fix a sequence of finite physical stopping times $\sigma_i$. On any
measurable $A$ where $\sigma_i\to\infty$ and
\begin{equation}\label{def:eq:nonvanishing}
 \limsup_i\Pp(F\mid\cF_{\sigma_i})>0
\end{equation}
almost surely, $\Pp(A\setminus F)=0$. In particular, if
$P_{\rm can}(F)>0$, the same conclusion holds on an event where
$\sigma_i\to\infty$ and the observed live state belongs infinitely often
to one fixed $\mathfrak S(K,D_0)$.
\end{proposition}
\begin{proof}
Fix $a>0$, an integer $n$, and $E\in\cF_n$. Among the first $m$ stops
qualifying for $E$, $\sigma_i\ge n$, $p_{\sigma_i}\ge a$, assign the
occurrence to the earliest qualifying \emph{time}, breaking ties by
index. Each assigned piece belongs to $\cF_{\sigma_i}$: by time $\sigma_i$
the occurrence and scores of all earlier stops, and those of simultaneous
stops with smaller index, are known. Formally intersect the qualifying
event at $i$ with the complements of the other qualifying events on
$\{\sigma_j<\sigma_i\}$ or $\{\sigma_j\le\sigma_i\}$ according to this
tie rule. Integrating $p_{\sigma_i}$ on its piece and adding gives
\[
 a\,\Pp(E,\ \exists i:\sigma_i\ge n,\ p_{\sigma_i}\ge a)
 \le \Pp(E\cap F)
\]
by increasing $m$. Approximate $F^c$ in symmetric-difference probability
by $E\in\cF_n$ with error $\eta$, possible by terminal measurability and
the increasing integer fields. The event of arbitrarily late crossings
of $a$ outside $F$ then has mass at most $\eta+\eta/a$. Send $\eta$ to
zero and use $a=1/l$. This proves the first implication on a single
full-measure set for the specified sequence. Intersect also the countably
many almost-sure versions in \eqref{def:eq:posterior} to obtain the second.
\end{proof}
In the homogeneous one-root model on survival, the live count and the
tested deficit both diverge. A recurrence estimate for local portions
of a surviving front would have to tolerate growth in the inherited
population and in the total missing mass.

\section{Inner and outer physical asymptotic envelopes}\label{def:sec:shapes}
Here the trace belongs to the actual epidemic. Its inner and outer limits give
examples of the observables in Theorem~\ref{def:thm:universality}. Their
description by coloring clocks below uses geometric estimates on a common
favorable event.
\subsection{Intrinsic definitions and invariance}
For a locally finite physical history with an eventual linear outer bound, define
\begin{align}
 K_{\rm in}&=\{x\in\R^d:\dist(x,t^{-1}H(t))\to0\},\label{def:eq:Kin}\\
 K_{\rm out}&=\{x\in\R^d:\liminf_{t\to\infty}\dist(x,t^{-1}H(t))=0\}.\label{def:eq:Kout}
\end{align}
The eventual outer bound gives a common compact container, and the
scaled initial point tends to zero. The limsup and liminf of the distance
functions are $1$-Lipschitz, so their zero sets are closed.
For $0<\theta<1$, monotonicity gives
\[
 \dist(\theta x,t^{-1}H(t))\le\theta\dist(x,(\theta t)^{-1}H(\theta t)).
\]
Taking upper or lower limits gives star-shapedness, and
$K_{\rm in}\subseteq K_{\rm out}$. For $n\le t\le n+1$, bound $H(t)$
between $H(n)$ and $H(n+1)$ before dividing by $t$. The endpoint
normalizations change distances by $O(1/n)$ under the outer bound.
Thus integer times give both limits even at cascades. Their zero sets
are measurable by rational spatial tests on compact balls and the common
Lipschitz bound. Finite cuts and translations preserve the envelopes as
in Section~\ref{def:sec:access}.

\subsection{Exact envelopes from the coloring clocks}\label{def:subsec:clockshapes}
For the trace--color comparison see \cite[Proposition~14.1]{def:Main}. In this subsection assume the following geometric inputs as explicit hypotheses, on the same fixed event $G$ of positive probability. The colored region is
\[
 \cC(t)=\bigcup_{\tau_z\le t}B_z,\qquad B_z=Lz+[-L/2,L/2]^d,
\]
and
\begin{equation}\label{def:eq:tracecolor}
 d_H(H(t),\cC(t))=o(t),\qquad
 \{Lz:\tau_z\le t\}\subset B(0,A_0+Wt),
\end{equation}
where $A_0<\infty$ is random and $W<\infty$ deterministic. The finite clocks satisfy $\tau_z\ge0$, $|\tau_z-\tau_w|\le\xi|z-w|_1$ for deterministic $\xi>0$, with $L>0$ and $W>0$. In~\cite[Proposition~14.1]{def:Main}, the first error in \eqref{def:eq:tracecolor} is in fact subpolynomial, obtained from the small exceptional-component bound. We do not use the active-annulus conclusion itself here, and we retain \eqref{def:eq:tracecolor} as an explicit input rather than silently extending it to the entire survival event.

For $x\in\R^d$ and $t>0$ write $z(t,x)=\lfloor tx/L\rfloor$ with componentwise flooring. Define
\begin{align}
 f_-(x)&=\liminf_{n\to\infty}\tau_{z(n,x)}/n,\label{def:eq:fminus}\\
 f_+(x)&=\limsup_{n\to\infty}\tau_{z(n,x)}/n.\label{def:eq:fplus}
\end{align}
We establish their regularity before identifying the sets.

\begin{lemma}[Regularity of the asymptotic clock functions]\label{def:lem:regular}
On $G$, $f_-,f_+$ are finite, positively homogeneous, and $\xi/L$-Lipschitz with respect to $|\cdot|_1$. There are deterministic $c,C>0$ such that
\begin{equation}\label{def:eq:fbound}
 c|x|\le f_-(x)\le f_+(x)\le C|x|.
\end{equation}
The lower and upper limits in \eqref{def:eq:fminus}--\eqref{def:eq:fplus} are unchanged by allowing real $t\to\infty$.
\end{lemma}
\begin{proof}
For every $x,y$ the rounding error in $|z(n,x)-z(n,y)|_1$ is at most a constant depending only on $d$; hence
\[
 |\tau_{z(n,x)}/n-\tau_{z(n,y)}/n|\le (\xi/L)|x-y|_1+O(n^{-1}).
\]
The lower and upper limits inherit the Lipschitz bound. The deterministic forcing inequality yields the upper linear bound and $f_\pm(0)=0$. At time $t=\tau_z$ the center $Lz$ is colored; the outer center bound in \eqref{def:eq:tracecolor} gives $|Lz|\le A_0+W\tau_z$. Thus $\tau_z\ge (|Lz|-A_0)/W$, and division by $n$ gives the lower bound in \eqref{def:eq:fbound}.

For fixed $x$, if $n\le t<n+1$, the indices $z(t,x)$ and $z(n,x)$ differ by at most $|x|_1/L+2d$ in lattice distance. Lipschitzness and the linear forcing bound imply that replacing $n$ by $t$ changes the normalized clocks by $O_x(1/n)$. This proves the real-time assertion. For $a>0$, $z(t,ax)=z(at,x)$; using real times and $\tau_{z(at,x)}/t=a\tau_{z(at,x)}/(at)$ proves positive homogeneity of both limits.
\end{proof}

\begin{theorem}[Exact clock characterization of the physical envelopes]\label{def:thm:clockshape}
Almost surely on $G$,
\begin{equation}\label{def:eq:clockshape}
 K_{\rm in}=\{x:f_+(x)\le1\},\qquad
 K_{\rm out}=\{x:f_-(x)\le1\}.
\end{equation}
In particular both sets contain a deterministic ball of positive radius and are contained in a deterministic bounded ball on $G$. For every unit $e$ their radial values are respectively $1/f_+(e)$ and $1/f_-(e)$.
\end{theorem}
\begin{proof}
First work with the colored region. If $f_+(x)<1$, then for all large real $t$, $\tau_{z(t,x)}<t$. The center $Lz(t,x)$ is colored and its distance from $tx$ is bounded by $L\sqrt d$. Hence $\dist(x,t^{-1}\cC(t))\to0$. If $f_+(x)=1$, then $f_+((1-\varepsilon)x)=1-\varepsilon$ for $0<\varepsilon<1$. Apply the preceding assertion to $(1-\varepsilon)x$; the triangle inequality gives upper limiting distance from $x$ at most $\varepsilon|x|$, and then let $\varepsilon\downarrow0$.

Conversely, suppose $\dist(x,t^{-1}\cC(t))\to0$. Select a colored block $B_{y(t)}$ with distance to $tx$ at most $o(t)+1$. Its center also has distance $o(t)$ from $tx$, since the block diameter is fixed. The clock bound gives
\[
 \tau_{z(t,x)}\le \tau_{y(t)}+\xi|z(t,x)-y(t)|_1\le t+o(t).
\]
Divide by $t$ and take the upper limit, obtaining $f_+(x)\le1$. This proves the inner equality for the colored region. For the outer equality, use times $t_j\to\infty$ on which $\tau_{z(t_j,x)}/t_j<1$ when $f_-(x)<1$, use the same radial approximation when $f_-(x)=1$, and use the converse selected-block argument along a sequence of times at which the distance tends to zero. These are exactly the corresponding lower-limit arguments and give the outer equality.

The distance-function difference between $t^{-1}H(t)$ and $t^{-1}\cC(t)$ is at most $t^{-1}d_H(H(t),\cC(t))=o(1)$ by \eqref{def:eq:tracecolor}. Thus both equalities transfer to the physical trace. The deterministic bounds and radial formula follow from Lemma~\ref{def:lem:regular} and homogeneity.
\end{proof}

\begin{corollary}[When the envelopes imply Hausdorff convergence]\label{def:cor:convergence}
On $G$, if $K_{\rm in}=K_{\rm out}=K$, then $d_H(t^{-1}H(t),K)\to0$. Conversely, if the rescaled physical trace has a compact Hausdorff limit $K$, the two envelopes equal $K$.
\end{corollary}
\begin{proof}
Compactness and the common Lipschitz bound give $\sup_{x\in K_{\rm in}}\dist(x,t^{-1}H(t))\to0$
by finite nets.
Every subsequential limit of rescaled trace points belongs to $K_{\rm out}$,
so the supremum of their distances to $K_{\rm out}$ tends to zero by the outer bound.
When the envelopes coincide these are the two Hausdorff bounds. Conversely
Hausdorff convergence implies uniform convergence of distance functions.
\end{proof}

\subsection{Rotational invariance and determinism}\label{def:subsec:isotropy}
The law of the physical epidemic from the canonical root is rotationally invariant. This is true of the physical envelope pair even if a particular grid-dependent favorable event $G$ is not invariant. The following observation avoids assuming rotation invariance of $G$.

\begin{lemma}[A deterministic envelope on a positive event is radial]\label{def:lem:rotation}
Suppose that, on some event of positive probability in the canonical model, $K_{\rm in}$ equals a fixed compact star-shaped set $K$. Then $K$ is invariant under $SO(d)$ and hence is a centered closed ball. The same statement holds for $K_{\rm out}$. If both envelopes are deterministic on $G$, with \eqref{def:eq:tracecolor}, then they are deterministic concentric balls with positive radii $v_{\rm in}\le v_{\rm out}<\infty$.
\end{lemma}
\begin{proof}
The probability $p$ that the physical inner envelope equals $K$ is positive. By isotropy, the event that it equals $RK$ has the same probability $p$ for every rotation $R\in SO(d)$. Distinct sets yield disjoint events. Thus the rotation orbit of $K$ contains at most $\lfloor1/p\rfloor$ elements. The map $R\mapsto RK$ is continuous in Hausdorff distance because $K$ is compact; $SO(d)$ is connected for $d\ge2$. A finite connected image consists of one element, so every rotation fixes $K$. A nonempty compact rotation-invariant star-shaped set containing the origin is a centered closed ball, with radius possibly zero. On $G$ the positive lower radius follows from Theorem~\ref{def:thm:clockshape}. The proof for the outer envelope is identical.
\end{proof}

\subsection{A conditional deterministic shape}
For the following conditional shape criterion, use
the original homogeneous, unit-range, rooted physical law, possibly on an
extension with measure-preserving projection to its original labeled
drivers. Brownian scaling gives the corresponding assertion at other
positive ranges with rescaled parameters. For margin $m<L$, let $V_L(t)$
consist of blocks at coordinate sup-distance at most $\max(m,0)$ from
$H(t)$ (distance is the infimum). Let $F_L(t)$ be their union after filling
finite complementary lattice components. Use the usual nearest-neighbor
lattice components in this construction.

\begin{criterion}[Directional clock limits on a common event]\label{thm:conditional-shape}
On one event $E$ of positive probability suppose $L,\xi>0$ are fixed,
$\tau_z\ge0$, $|\tau_z-\tau_w|\le\xi|z-w|_1$, and the colored centers
are eventually bounded in norm by $Vt$ for some finite $V>0$. Suppose
$H(t)\subseteq\cC(t)$ and eventually the Euclidean Hausdorff distance
between $H(t)$ and $\cC(t)$ is at most $\sqrt t$. Assume there is an
exceptional set of lattice sites with finite components, such that every
colored site outside it is in $V_L(t)$ by time $t$. For some $C>0$,
eventually every exceptional component meeting the lattice one-norm
ball of radius $R$ has one-norm diameter at most
$\exp(C\log\log R\,\log\log\log R)$. The geometric witnesses may depend
on the sample. If on this same event
$\tau_{nu}/n\to\ell(u)$ simultaneously for all $u\in\Z^d$, with all
$\ell(u)$ deterministic, then for one deterministic $v>0$,
\[
 d_H(t^{-1}H(t),\overline B(0,v))\to0,\qquad
 B(0,(1-\epsilon)vt)\subset F_L(t)\subset B(0,(1+\epsilon)vt)
\]
eventually for the inclusions, for every $0<\epsilon<1$. The inner
inclusion also holds with a closed ball, and for $\epsilon\ge1$ it is
read as the norm inequality $|x|\le(1-\epsilon)vt$.
\end{criterion}
\begin{proof}
Subsequences give $\ell(ku)=k\ell(u)$. The Lipschitz clock bound
therefore extends $q(Lu/j)=\ell(u)/j$ uniquely to a deterministic,
continuous positively homogeneous $q$ on $\R^d$. Flooring at a real
scale along any fixed rational ray costs $O(1)$ in clock time compared
with the nearest integer multiple on that ray. On each bounded ball
a finite rational net and the same Lipschitz bound give
$\max_{|Lz|\le Mt}|\tau_z-q(Lz)|=o(t)$. The colored-center and forcing
bounds give positive lower and finite upper linear bounds for $q$.
Thus both limiting sublevels in Theorem~\ref{def:thm:clockshape} are
$\{q\le1\}$ (the proof there works with the sample's outer bound).
The physical Hausdorff limit is this fixed set. Its event under the
original law has probability at least the probability of $E$ by the
projection hypothesis. Lemma~\ref{def:lem:rotation} makes the set a
ball, so $q(x)=|x|/v$.

Eventually all centers within $(1-\epsilon/2)vt$ are colored. A block
touching the smaller closed ball lies there with an order-$t$ margin.
If it is exceptional, its entire component and external neighbors are
within the larger colored ball for large $t$, by the uniform $o(t)$
diameter bound. All external neighbors are visited, so filling includes
the block. A nonexceptional such block is already visited. Conversely
each visited block is at lattice one-distance at most $d$ from a colored
block, because $H(t)\subseteq\cC(t)$ and $\max(m,0)<L$. Forcing gives
coloring by $t+d\xi$. The clock estimate then places all visited centers
within $(1+\epsilon/2)v(t+d\xi)$ eventually. From a site outside that
radius an outward nearest-neighbor ray avoids the visited set, so filling
does not add such a center. Block diameters and the fixed time delay fit
inside the remaining margin. The proof needs the exceptional-component
and visitation hypotheses for the filled conclusion.
\end{proof}

\section{Spatial abundance of asymptotic regimes}\label{def:sec:abundance}
The finite-state accessibility theorem concerns the law of an individual epidemic. We now obtain a pathwise result for an entire collection of hypothetical epidemics in one marked environment. The argument uses spatial ergodicity, not recurrence of the actual infectious state. This section uses only the homogeneous marked Poisson law, the locally finite physical solver and finite-deficit change of measure; it does not require the strengthened favorable event $G$ or the trace--color comparison.

\subsection{Rooted experiments and spatial mixing}
Let $\Pi$ be the stationary marked Poisson population, without the extra distinguished root. A translation acts on the initial positions and on all spatial coordinates of the trajectories, leaving the Brownian increments and potential removal marks unchanged. For each atom $i$ of $\Pi$, let $H_i(t)$ be the hypothetical epidemic in which $i$ alone starts infectious and all other atoms of $\Pi$ start susceptible. When computing its physical envelopes by \eqref{def:eq:Kin}--\eqref{def:eq:Kout}, replace $H_i(t)$ by $H_i(t)-X_i(0)$. We denote the resulting envelopes by $K_{\rm in}^i,K_{\rm out}^i$. Its survival event is denoted by $\Surv_i$. These hypothetical epidemics are different solvers of the same marked input, not independent experiments and not branches of the actual epidemic.

For a fixed atom under the Palm law, translation by its initial position gives precisely the canonical one-root law $P_{\rm can}$: the selected root has independent original marks, and the remaining population is homogeneous Poisson. The locally finite solver and outer bound therefore hold simultaneously for every atom almost surely, by Mecke and exhaustion by bounded initial-position boxes. Measurability of the rooted experiments follows from the chronological solver and the countable distance-function representation in Section~\ref{def:sec:shapes}. In particular the inner and outer envelopes are compact random sets. Their definition is also valid for an extinct trial, but below we will restrict to surviving trials when taking extrema.

Fix a measurable event $F$ of the centered rooted epidemic, and put $p_F=P_{\rm can}(F)$. We primarily use asymptotic events intersected with survival. An atom is called an $F$-good root if its hypothetical epidemic satisfies $F$. No independence is asserted between these good-root indicators.

\begin{lemma}[Spatial mixing of the full marked input]\label{def:lem:spatialmix}
The marked Poisson process is mixing under translations in $\R^d$, and under translations in any fixed nonzero linear subspace. In particular, every measurable translation-covariant factor is ergodic under the integer translation lattice in such a subspace (with any fixed orthonormal coordinate system there).
\end{lemma}
\begin{proof}
Use initial positions as ground points and mark each by its entire
increment path and potential clock. These iid marks have a probability
law on a standard Borel space, given a compatible Polish realization.
Marked Poisson mixing \cite[Proposition~8.13 and Exercise~10.1]{LastPenrose}
applies since translations act only on the ground points. Its limit as
$|y|\to\infty$ holds along any fixed subspace or its integer lattice.
Pulling back invariant events proves ergodicity of each factor.
\end{proof}

\subsection{The ergodic density theorem}
For a unit vector $e$, fix an orthonormal coordinate system on $e^\perp$, and use $|\cdot|_{\infty,e}$ for its maximum norm. For a bounded interval $I$ of positive length, write
\[
 Q_R(e,I)=\{x:x\cdot e\in I,\ |x-(x\cdot e)e|_{\infty,e}\le R\}.
\]
Thus $Q_R(e,I)$ is a longitudinal slab of fixed thickness and transverse side length $2R$.

For almost-sure averages of the integrable cell counts we use the pointwise ergodic theorem~\cite[Theorem~1.3]{Lindenstrauss} on integer cubes, also for the transverse lattice acting on a slab of fixed thickness.

\begin{theorem}[Ergodic abundance of rooted regimes]\label{def:thm:abundance}
In the original homogeneous one-root model, for each fixed $F$, almost surely
\begin{equation}\label{def:eq:fullabundance}
 \lim_{R\to\infty}\frac{\#\{i:X_i(0)\in[-R,R]^d,\ F_i\}}{(2R)^d}
 =\lambda p_F,
\end{equation}
where $F_i$ denotes occurrence of $F$ for the hypothetical rooted experiment. For each fixed $e,I$,
\begin{equation}\label{def:eq:slababundance}
 \lim_{R\to\infty}\frac{\#\{i:X_i(0)\in Q_R(e,I),\ F_i\}}
 {|I|(2R)^{d-1}}=\lambda p_F
 \qquad\text{almost surely}.
\end{equation}
The assertions hold simultaneously for any preassigned countable family of events $F$ and specified orthonormal frames (with longitudinal directions $e$), and, for those frames, for every bounded interval of positive length. If $p_F=0$, almost surely no atom anywhere is an $F$-good root.
\end{theorem}
\begin{proof}
The locally finite measure $\Xi_F=\sum_i\ind_{F_i}\delta_{X_i(0)}$ is a
measurable translation-covariant factor by centering. The marked Mecke
identity \cite[Theorem~4.1]{LastPenrose} gives
$\Ee\Xi_F(A)=\lambda|A|p_F$: the inserted particle supplies the independent
root mark, with the remaining Poisson population unconditioned.

Apply \cite[Theorem~1.3]{Lindenstrauss} to counts on translates of
$[0,1)^d$ under $\Z^d$. For a fixed frame and longitudinal interval $I$,
use instead tiles $I\times[0,1)^{d-1}$ in frame coordinates and the
transverse $\Z^{d-1}$ action. Both actions are ergodic by
Lemma~\ref{def:lem:spatialmix}, and their integrable counts have means
$\lambda p_F$ and $|I|\lambda p_F$. Integer cubes form tempered
F{\o}lner sequences in both ranks ($d\ge2$). Squeezing the real-radius
windows between the tile unions at $\lfloor R\rfloor-1$ and
$\lfloor R\rfloor+2$ gives both limits, since the bounding volumes have
ratio tending to one. Intersect over the prescribed countable events,
frames and rational endpoints, then approximate every interval from
within and without. For $p_F=0$, zero expected count on each integer
box excludes such roots everywhere.
\end{proof}

If $p_F>0$, every fixed longitudinal slab therefore contains infinitely many $F$-good hypothetical roots with positive transverse density. If different asymptotic regimes have positive canonical probability, they coexist spatially in almost every marked environment. This conclusion is not a statement about the actual epidemic's ability to activate any of those roots.

\subsection{Transfer after the actual finite infection history}
Here the original epidemic starts with one infectious root at zero and
the homogeneous Poisson bath; the initial full-population count uses
the Poisson atoms, excluding the extra initial root.
Fix countable event and direction families as in Theorem~\ref{def:thm:abundance}. At a completed actual infection record $s$, remove all labels that have been infected by time $s$, including the original root and every currently infectious label. Shift the remaining particles to time zero, retaining their future Brownian increments and potential marks. Call the resulting marked configuration $\Pi_s^{S}$. Its atoms are exactly the still-susceptible population. A rooted experiment in $\Pi_s^{S}$ starts one of these atoms infectious and all its other atoms susceptible; center the resulting physical envelopes at that atom's position at time $s$.

\begin{theorem}[Abundance in the residual susceptible environment]\label{def:thm:residual}
Almost surely, simultaneously at every actual infection-birth time (including the completed time-zero cascade) and every deterministic nonnegative rational time, the residual configuration $\Pi_s^S$ has the following properties:
\begin{align}
 \lim_{R\to\infty}\frac{\Xi_{F,s}([-R,R]^d)}{(2R)^d}&=\lambda p_F,\label{def:eq:residualcube}\\
 \lim_{R\to\infty}\frac{\Xi_{F,s}(Q_R(e,I))}{|I|(2R)^{d-1}}&=\lambda p_F,\label{def:eq:residualslab}
\end{align}
where $\Xi_{F,s}$ counts $F$-good roots for the hypothetical residual experiments. In particular no root realizes a zero-canonical-probability event from the selected family. The same conclusions hold simultaneously along any additionally specified countable family of finite physical stopping times.
\end{theorem}
\begin{proof}
Let $\mathcal E$ be the homogeneous marked-configuration event in
Theorem~\ref{def:thm:abundance}, including the all-root regularity and
outer bound, the prescribed families and rational interval endpoints.
At an a.s.-finite stop $\sigma$ of the completed direct chronology,
Theorem~\ref{def:prop:remainder} identifies the entire marked susceptible
population after erasure and shift. Given $h$ it is Poisson with intensity
$\lambda\rho_h(y)\,dy\,D^+$. Its finite deficit and
Lemma~\ref{def:lem:equiv} with $U=\varnothing$ transfer $\mathcal E$
by one-sided absolute continuity. Integrate over $h$, including an empty
live roster.

Put $S_j=\inf\{t:n(t)\ge j\}$, $j\ge1$, with $\inf\varnothing=\infty$.
Local finiteness and completion of each cascade give
$\{S_j\le t\}=\{n(t)\ge j\}\in\cF_t$. Hence
$S_j\wedge m$ is a finite physical stop for each positive integer $m$.
Every positive birth time is one of these cuts (choose $j$ crossed by
the jump and $m>S_j$), also for simultaneous births. Include zero, the
rational times and the additionally prescribed stops in the same
countable intersection. Rational endpoint approximation gives all the
stated slabs at each cut.

A separate transfer covers finite times selected from whole packets. For
a prescribed measurable recipe depending only on the root and an ordered
tuple of distinct ambient packets, erase the root and the entire selecting
tuple. In the factorial Mecke argument of \cite[Lemma~3.3]{PaperII}, given
the root and the insertions, the time is fixed for the independent
remainder. Lebesgue-stationary Brownian positions, fresh increments and
independent positive-time Poisson marks give the homogeneous marked law
after shifting. The expected number of failing tuples in each initial box
is therefore zero. Exhausting boxes and tuple lengths and intersecting
over the prescribed countable family of recipes gives the conclusion on
one probability-one event for all actual such tuples and recipes. For the
empty tuple only the root is conditioned on and erased.
\end{proof}

\begin{remark}[The order of quantifiers]\label{def:rem:order}
Theorem~\ref{def:thm:residual} allows the record $s$ to be chosen from the indicated random countable collection. Its limit is taken as $R\to\infty$ for each such record. It provides neither a rate of convergence uniform in $s$ nor abundance inside a transverse radius $R(s)$ prescribed in advance. In particular the diverging deficit of Theorem~\ref{def:thm:deficit} is compatible with the exact density $\lambda p_F$ at each finite record. A prospective use of good roots at a front whose spatial extent grows with $s$ needs further control of this order of limits.
\end{remark}

\section{Deterministic extremal envelopes across hypothetical roots}\label{def:sec:extremal}
Assume henceforth in this section that $P_{\rm can}(\Surv)>0$. For $\sigma\in\{\mathrm{in},\mathrm{out}\}$, let $K_\sigma^{i,s}$ be the centered envelope of the hypothetical trial at a susceptible root $i$ in $\Pi_s^S$. At every record covered by Theorem~\ref{def:thm:residual}, define
\begin{align}
 \mathfrak K_\sigma^{\min}(s)&=\bigcap_{i:\,\Surv_i^{s}} K_\sigma^{i,s},\label{def:eq:minenv}\\
 \mathfrak K_\sigma^{\max}(s)&=\overline{\bigcup_{i:\,\Surv_i^{s}} K_\sigma^{i,s}}.\label{def:eq:maxenv}
\end{align}
The index set contains only surviving hypothetical trials in the residual environment. It is almost surely nonempty, by the abundance of the event $\Surv$. Centering at each trial's own starting point is essential. These sets describe the extremal possibilities of the residual environment; they are not the inner and outer envelopes of the actual epidemic.

\begin{theorem}[Deterministic extremal envelopes]\label{def:thm:extremal}
There are deterministic radii $r_\sigma^{\min},r_\sigma^{\max}$ with $0\le r_\sigma^{\min}\le r_\sigma^{\max}<\infty$, depending only on the model parameters, such that almost surely, simultaneously at all records of Theorem~\ref{def:thm:residual},
\begin{equation}\label{def:eq:extremalballs}
 \mathfrak K_\sigma^{\min}(s)=\overline B(0,r_\sigma^{\min}),\qquad
 \mathfrak K_\sigma^{\max}(s)=\overline B(0,r_\sigma^{\max}).
\end{equation}
The same deterministic sets describe the intersection and the closed union of the envelopes of all surviving hypothetical roots in the original homogeneous environment. Moreover,
\[
 r_{\rm in}^{\min}\le r_{\rm out}^{\min},\qquad
 r_{\rm in}^{\max}\le r_{\rm out}^{\max}.
\]
No equality of the minimum and maximum radius for either envelope type is asserted.
\end{theorem}
\begin{proof}
Under $Q=P_{\rm can}(\cdot\mid\Surv)$ write $d_\sigma^-(x),d_\sigma^+(x)$
for the essential infimum and supremum of $\dist(x,K_\sigma)$. Test
Theorems~\ref{def:thm:abundance} and~\ref{def:thm:residual} with
$\Surv\cap\{\dist(x,K_\sigma)<q\}$ and
$\Surv\cap\{\dist(x,K_\sigma)>q\}$ for rational $x,q$ and both types.
A positive-probability test is realized, and a null test is realized by
no root. Hence on the same event in the homogeneous environment and at
all stated cuts,
\begin{align}
 \inf_{i:\Surv_i^s}\dist(x,K_\sigma^{i,s})&=d_\sigma^-(x),
 \label{def:eq:infimumroots}\\
 \sup_{i:\Surv_i^s}\dist(x,K_\sigma^{i,s})&=d_\sigma^+(x).
 \label{def:eq:supremumroots}
\end{align}
The surviving family is nonempty; all four functions are $1$-Lipschitz
and the equalities extend to every $x$. Their zero sets give the closed
union and the intersection, respectively. Only the zero set of the
supremum is needed for the intersection.

Section~\ref{def:sec:shapes} and the simultaneous outer bound make both
sets compact, star-shaped and containing zero. Rotation invariance of
$Q$ makes both essential extrema radial, hence each zero set is a closed
ball. The radii depend only on the canonical physical law, common to all
faithful representations by finite-history uniqueness. The radius
inequalities follow from inclusion for each root and for each family.
\end{proof}

\subsection{The relation to universal essential speed bounds}
Theorem~\ref{def:thm:universality} already implies common null events for the conditional-on-survival envelope and speed laws from every admissible finite live state. Theorem~\ref{def:thm:extremal} is stronger in a different respect: it realizes the essential geometric extrema within a single environment. More generally, take a countable base for the space of pairs of nonempty compact subsets of the common bounding ball, with the product Hausdorff metric. Applying the abundance theorem to survival intersected with each base event shows that the closure of the set of realized surviving-root envelope pairs is exactly the topological support of the canonical conditional-on-survival envelope-pair law. Indeed every base event of positive probability is realized by infinitely many roots, and every zero-probability base event contains none. This holds at all the stated residual records. The same reasoning applies to the corresponding homogeneous environment.

For completeness, the essential directional bounds
\[
 \underline v=\essinf_Q V_e^-,\qquad \overline v=\esssup_Q V_e^+
\]
are independent of direction by canonical rotation invariance and independent of the finite live starting state by Theorem~\ref{def:thm:universality}. They satisfy $0\le\underline v\le\overline v<\infty$. These are deterministic bounds, not realized deterministic values. In particular, the manuscript's positive lower bound on $\cG_\alpha$ need not imply a strictly positive essential lower bound on the entire survival event. The outer support has an exact geometric interpretation: for any one history with the eventual outer bound,
\[
 V_e^+=\max_{x\in K_{\rm out}}x\cdot e.
\]
For the upper inequality, choose times approaching the upper limiting support and extract a convergent subsequence of rescaled near-maximizers, whose limit belongs to $K_{\rm out}$. For the lower inequality, approximate each point of $K_{\rm out}$ along its realizing subsequence of rescaled traces. Consequently $r_{\rm out}^{\max}=\overline v$ by the essential-extremum characterization in Theorem~\ref{def:thm:extremal}. In contrast, the lower limit of the support functions need not equal the support function of $K_{\rm in}$; the two operations are not interchangeable. We therefore keep the intrinsic inner-envelope characterization rather than identifying its radius with an unproved lower-support identity.

\section{Recovery of the canonical law far from a fixed depleted history}\label{def:sec:remote}
The preceding spatial abundance results concern rooted experiments attached to atoms of one residual configuration. We now study a different, annealed comparison: start a single independent infective at a deterministic point $y$ in a specified depleted Poisson bath. No other inherited infectives are kept. This is a hypothetical restart, not an assertion about the complete actual future after that point becomes infected.

Let $0\le\rho\le1$ with $D(\rho)<\infty$ as in \eqref{def:eq:initialD}, and denote the one-root law at $y$ by $P_\rho^y$. Fix a measurable event $F$ of the rooted physical epidemic, described in coordinates centered at the root. Write $p_F=P_{\rm can}(F)$. The event may depend on the entire future. All asymptotic survival and envelope events considered above are examples.

\subsection{An entire-future comparison from local deficit and approximation error}
Under the homogeneous marked input law, write $f(\Pi)$ for the conditional probability of $F$ in the one-root experiment at the origin, where the independent root packet is averaged out. Then $0\le f\le1$ and $\Ee_1 f=p_F$. Let $\theta_y\Pi$ denote recentering the population at $y$ (subtracting $y$ from its positions and trajectories). For $R>0$, put
\begin{equation}\label{def:eq:approxF}
 f_R=\Ee_1[f\mid \Pi|_{B(0,R)}],\qquad
 \varepsilon_F(R)=\Ee_1|f-f_R|,
\end{equation}
where the restriction is by initial position and retains full marked packets. The increasing restriction sigma-fields generate the entire input sigma-field, so $\varepsilon_F(R)\to0$ by the bounded martingale convergence theorem. This is a qualitative approximation of an infinite-horizon observable, not a finite-horizon localization estimate for the epidemic.

For a prospective root at $y$, define its local susceptible deficit at radius $R$ by
\[
 D_\rho(y,R)=\lambda\int_{B(y,R)}(1-\rho(x))\,dx.
\]

\begin{theorem}[Localized entire-future probability comparison]\label{def:thm:localF}
For every such $\rho,F,y,R$,
\begin{equation}\label{def:eq:localF}
 \left|P_\rho^y(F)-p_F\right|
 \le e^{D(\rho)}\varepsilon_F(R)+1-e^{-D_\rho(y,R)}.
\end{equation}
In particular, if $p_F>0$, then whenever
\[
 e^{D(\rho)}\varepsilon_F(R)\le p_F/4,
 \qquad D_\rho(y,R)\le p_F/4,
\]
one has $P_\rho^y(F)\ge p_F/2$. This does not require strict positivity of $\rho$.
\end{theorem}
\begin{proof}
The full marked Poisson likelihood ratio from Lemma~\ref{def:lem:equiv}, with empty exclusion region $U$, is
\[
 Z_\rho(\Pi)=e^{D(\rho)}\prod_{i\in\Pi}\rho(X_i(0)),
 \qquad 0\le Z_\rho\le e^{D(\rho)},\quad \Ee_1 Z_\rho=1.
\]
This density is valid even if $\rho$ vanishes on a set of positive measure. The root's packet remains independent, so spatial covariance of the rooted solver gives
\begin{equation}\label{def:eq:restartdensity}
 P_\rho^y(F)=\Ee_1[Z_\rho f(\theta_y\Pi)].
\end{equation}
By stationarity and $\Ee_1 f_R=p_F$,
\begin{align*}
 |P_\rho^y(F)-p_F|
 &\le \Ee_1[Z_\rho|f(\theta_y\Pi)-f_R(\theta_y\Pi)|]\\
 &\quad+|\Ee_1[Z_\rho f_R(\theta_y\Pi)]-\Ee_1 f_R|\\
 &\le e^{D(\rho)}\varepsilon_F(R)
   +|\Ee_1[Z_\rho f_R(\theta_y\Pi)]-\Ee_1 f_R|.
\end{align*}
The remaining term compares a $[0,1]$-valued observable of the marked restriction to $B(y,R)$ under the depleted and homogeneous Poisson inputs. Their restriction laws can be coupled by adding an independent missing population of total intensity $D_\rho(y,R)$. They agree if the missing restriction is empty, which has probability $e^{-D_\rho(y,R)}$. This bounds the second term by $1-e^{-D_\rho(y,R)}$. The estimate applies to the complete packets of the missing or common atoms. No monotone comparison of the resulting SIR histories is used. This proves \eqref{def:eq:localF}; its lower bound follows using $1-e^{-x}\le x$.
\end{proof}

\begin{corollary}[Remote recovery of canonical event probabilities]\label{def:cor:remote}
For every fixed finite-deficit profile $\rho$ and every fixed measurable rooted event $F$,
\begin{equation}\label{def:eq:remote}
 \lim_{|y|\to\infty}P_\rho^y(F)=P_{\rm can}(F).
\end{equation}
The convergence is uniform outside sufficiently large balls for this fixed $\rho,F$. In particular, a positive-probability canonical asymptotic regime has probability at least half its canonical probability at every sufficiently remote hypothetical root.
\end{corollary}
\begin{proof}
For each integer $R>0$, Theorem~\ref{def:thm:localF} and $1-e^{-u}\le u$
give
\[
 \sup_{|y|\ge A}|P_\rho^y(F)-p_F|
 \le e^{D(\rho)}\varepsilon_F(R)+
       \lambda\int_{|x|\ge A-R}(1-\rho(x))\,dx .
\]
Let $A\to\infty$ with $R$ fixed, using finite deficit, then $R\to\infty$
through integers, using $L^1$ convergence of the local conditional
expectations. In fact $R\ge n$ gives $\varepsilon_F(R)\le2\varepsilon_F(n)$
by nesting and conditional-expectation contraction. For $p_F>0$ take the
error smaller than $p_F/2$.
\end{proof}

The dependence on the profile cannot be dropped. Translate a hole of
radius $r$ together with the trial root. The missing mass stays fixed,
but the chance of an ambient birth in the initial closure stays zero,
while under the homogeneous law it is $1-e^{-\lambda|B(0,r)|}$.

\subsection{Application and limitation at a forward record}
Suppose a physical comparison record $s$ has the forward-freshness profile bound, supplied by an appropriate earlier moving-plane comparison,
\begin{equation}\label{def:eq:forwardrho}
 1-\rho_s(x)\le C_0 e^{-\beta(x\cdot e-h_e(s))_+},\qquad \beta>0.
\end{equation}
We retain this as an explicit hypothesis on the record, not as an assertion that every physical record enjoys this precise bound. If a prospective root $y$ satisfies $y\cdot e\ge h_e(s)+R+g$, $g\ge0$, then for every $x\in B(y,R)$ we have $x\cdot e-h_e(s)\ge g$. Consequently
\[
 D_{\rho_s}(y,R)\le \lambda C_0\omega_d R^d e^{-\beta g}.
\]
Conditional on that physical record, Theorem~\ref{def:thm:localF} gives the one-root hypothetical comparison
\begin{equation}\label{def:eq:frontcomparison}
 |P_{\rho_s}^y(F)-p_F|
 \le e^{D_s}\varepsilon_F(R)+ C R^d e^{-\beta g}.
\end{equation}
The second term can be made small by increasing the forward gap. But the first uses the total deficit, which is of order $s^d$ on $\cG_\alpha$ by Theorem~\ref{def:cor:volume}. We know only $\varepsilon_F(R)\to0$, without a rate. Neither Corollary~\ref{def:cor:remote} nor \eqref{def:eq:frontcomparison} yields a radius and forward gap bounded or sublinear in the age $s$ uniformly over the actual evolving profiles. Moreover, even if the hypothetical probability in \eqref{def:eq:frontcomparison} were close to $p_F$, we would still need a comparison with the full epidemic that retains the inherited infectious population. Permanent removal makes that a separate problem. The entire-future Poisson comparison addresses the susceptible bath, not that problem of competing transmissions.

\section{Original-law carrier comparison}
We now retain the full roster of particles infectious at the stop and ask whether the actual
continuation can reach a target hit by a reference epidemic. Use the
homogeneous one-root model of Section~\ref{def:sec:setup}, with $d\ge2$, $r>0$, $0<\lambda<\lambda_c^{\rm G}(d,r)$ and $\alpha>0$. The finite-time SI envelope gives a locally finite, complete history on the original paths and clocks.

Let $\sigma\ge0$ be an almost surely finite stopping time for the completed
\emph{direct chronological infection filtration}. The stopped record $\Hh$
includes time $\sigma$, the infected history observed up to it and its completed
contact closure. It does not reveal future paths or the unobserved particles, including information encoded by their global initial-position ranks. Use intrinsic or chronological identifiers, not ranks depending on the unseen bath.
Write $k(h)$ for the live count and work at a record $h$ with $k=k(h)\ge1$. Write time relative to
$\sigma$. Choose one live root $x$ by a measurable rule on $h$, for example the
first live key in the record's order. All $k$ roots start the actual continuation
$A$. For a fixed deterministic closed $D\subseteq\R^d$, write $H_A,H_B$ for
the first times an infectious particle of $A,B$ is in $D$, with $\inf\varnothing
=\infty$. Set $H_A=0$ if the physical past already reached
$D$. For the purely prospective comparison use the solver's future hit and
disable the past-visit flag throughout the controller. The absolute
deadline identity below uses the past-inclusive convention.

There are two possible one-root references $B$. In the \emph{shared-bath
comparison}, $B$ starts from $x$ with exactly the susceptible population of $A$.
In the \emph{canonical comparison}, $B$ starts from $x$ with a homogeneous
Poisson population of intensity $\lambda$. Each background label with restart
position $y$ enters $A$ independently with probability $\rho_h(y)$ given the
canonical marked input. Here $\rho_h$ is the exact stopped retention profile
specified below. Both experiments share each common particle's physical motion
and clock. Write $P_h^{\rm joint}$ for the joint law in the chosen experiment. Its $A$-marginal is $P_h^{\rm phys}$ with the stopped past appended, as proved in Section~\ref{C:sec:core}.

On $\{H_B<\infty\}$ choose a simple transmitting genealogy
$\gamma=(i_0,\ldots,i_m)$ ending at the first hit, with $i_0=x$, reference
births $0=\beta_0\le\cdots\le\beta_m\le H_B$ and $\beta_*=\beta_m$.
The choice in Section~\ref{C:sec:core} is the same at every horizon containing the hit.
Let $E_\gamma$ mean that every nonroot route label belongs to $A$. This event is
certain for the shared bath. In the canonical experiment put
\[
  W_h(\gamma)=\prod_{j=1}^m\rho_h(X_{i_j}(0)).
\]
An empty product is one. Set $\beta_*=0$ and $W_h=1$ on a nonhit, where neither
quantity contributes. For a horizon $0\le T<\infty$, put
$L_T=\{H_B\le T\}\cap E_\gamma$.

\subsection{Identification at the stop and on finite time intervals}\label{C:sec:core}
\paragraph{The conditional experiment.}
By Theorem~\ref{def:prop:remainder}, on each original stopped restriction with $k$ live keys, the live increments given $h$ are
independent Brownian motions, their residual lives are independent
$\mathrm{Exp}(\alpha)$, and the virgin packets are an independent Poisson
random measure of intensity
\begin{equation}\label{C:eq:stopped}
 \lambda\rho_h(y)\dd y\,\mathbb W_y^+(\mathrm dw)\,\mathsf P_\alpha(\mathrm d\pi).
\end{equation}
Here $\mathbb W_y^+$ starts the Brownian path at $y$, $\mathsf P_\alpha$ is
the positive-time Poisson clock law and $(h,y)\mapsto\rho_h(y)\in[0,1]$ is
measurable. In particular this description concerns all current roots. The
auxiliary collar exploration is absent from the conditioning.

To realize the canonical coupling, sample the $k$ independent live paths and
clocks and an independent homogeneous path-and-clock Poisson population.
Attach independent uniform variables $U_i$ to its points. Use $U_i\le\rho_h(y_i)$
for actual susceptibility. Poisson thinning gives exactly \eqref{C:eq:stopped}.
Share the selected root and all retained path-and-clock packets across $A,B$.
The other $k-1$ roots are actual-only. For the shared-bath experiment use the
retained bath on both sides. Each live root carries its entire strictly positive-time potential
clock from Theorem~\ref{def:prop:remainder}; its first mark removes it.
Ambient labels carry marks both before and after infection.

\paragraph{Labels and the actual marginal.}
Starting positions at the restart distinguish Poisson points almost surely.
Use the model's fixed measurable, position-based enumeration of the canonical
population in slots $\mathbb N^2$ (unoccupied slots are inactive). On a
$k$-root stratum the global label set is the disjoint sum
$I_k=\{0,\ldots,k-1\}\sqcup\mathbb N^2$. Keep the same slot identifiers
and encodings in every restriction. Physical label information can also be retained. Before
projection to restart positions and future packets, Theorem~\ref{def:prop:remainder} gives a Poisson measure
of the original virgin packets restricted to histories avoiding the past
infectious tube. Disintegrate this intensity under the restart-packet map and
independently attach the original prehistories and initial keys to its retained
atoms. This marking recovers the restricted packet law: integration against the
mark kernel recovers its intensity and the Poisson Laplace functional recovers
its distribution. The path spaces and the counting-measure spaces are standard
Borel. Equivalently one may first disintegrate the past at the endpoint $y$:
tube avoidance uses only the past, so the future Brownian motion and positive
clock in \eqref{C:eq:stopped} are independent of that past given $y$.
The live keys are already in $h$. The conclusions concern the epidemic and
its physical record under the original law. Raw noise on unused auxiliary
coordinates may be added by conditional sampling if it is to be recorded.

\begin{lemma}[Exact finite determination]\label{C:lem:core}
For almost every $h$ with $k\ge1$, the two coupled epidemics through any finite
$T$ can be computed on a finite set $C_T$ determined by the geometry before
examining a clock or coin. This holds simultaneously for all clock fields and
retentions on that geometry. Infection times through $T$, hits by each $t\le T$,
and the selected route on a hit agree with their full-population values. The
birth and hit statements also hold when cutting the native physical history.
\end{lemma}
\begin{proof}
Use the paths of all $k$ roots and the full homogeneous Poisson bath, even in the
shared-bath experiment. Let $C_T$ contain every label reached from any root by
a finite SI contact chain at nondecreasing times in $[0,T]$, including the roots.
For a finite list of roots, take the suffix of each SI chain from its
last initial root. It belongs to the homogeneous one-root SI core there.
The union of these finitely many cores is finite on each bounded horizon by the subcritical SI envelope and finite
visitor localization \cite[Propositions~8.1 and~8.3]{def:Main}
(see also \cite[Section~6, Proposition~6.1]{PaperII}). Intersect over
integer horizons. For each fixed word of labels, existence of ordered
contact times is a closed constraint projected off a compact simplex.
Countably many words give measurable membership in $C_T$.

With any clocks and retention mask, every finite infection ancestry is an
SI chain. No contact from its last carrier by $T$ can reach an eligible
label outside $C_T$, since appending that contact extends the chain.
Thus the finite solution is complete there and extends to the full input
through $T$. In either direction the first putative discrepancy has the
same live seeds after removals and the same least contact closure. Finite
ancestry excludes a spontaneous component. This is a deterministic
comparison on the common geometry, including equal-time chains.

For the native cut use the pathwise rebasing in
Theorem~\ref{fut:thm:future}: take all live seeds and virgin labels after
completed closure at $\sigma$. Concatenating a root-to-seed SI ancestry
with any rebased SI chain puts it in the original core through $\sigma+T$.
The same finite comparison therefore identifies the original cut on its
own sample.

Infection-time agreement on $[0,T]$ suffices for an actual infectious visit.
For a closed $D$ and $t\le T$, the hit has occurred by $t$ exactly when some
label $i$ has $b_i\le u<d_i$, $X_i(u)\in D$ for some $u\le t$. For attainment, take visit times decreasing to the finite infimum. On a
bounded interval there are finitely many candidate labels, so one label occurs
along a subsequence. The limit is at least its birth and strictly below its
removal, since even the first visit of the subsequence precedes removal. Continuity and closedness finish the argument.
This handles a hit at $T$, at a birth, or at time zero.

At the first finite reference visit $t=H_B$, truncate the reference birth
field by assigning infinity to births after $t$. Draw $p\to i$ if both
births remain finite, $b_p\le b_i<d_p$, $i$ is eligible in the reference
and the paths are within range at $b_i$. The causal suffix of the parent's
clock decides this test. Fix the model's natural-number encodings of $I_k$
and of pairs $(m,f)$, $f:\{0,\ldots,m\}\to I_k$ (the dependent pairs
of a length and an indexed tuple). All comparisons of codes below use
these encodings on the original label space, including on a finite core.

The $n$th graph layer consists of endpoints of walks of exactly $n$ edges
from the chosen root. For a reachable vertex $i$, its rank $l(i)$ is the
least layer containing it. The parent of a reachable nonroot is the
least-coded reachable $p$ with $p\to i$ and $l(p)<l(i)$. This is exactly
the least predecessor at the preceding distance: appending the edge gives
$l(i)\le l(p)+1$, and a shortest walk supplies such a predecessor.
Select the least-coded pair $(m,f)$ with $f$ injective, starting at the
root, using these parent edges successively, all its vertices born, and
its last vertex infectious in $D$ at $t$. Finite ancestry reaches a
terminal visitor and decreasing parent ranks reach the root. Hence a
candidate exists, including the length-zero case. The least-code tests
are measurable: membership in a layer is a countable union of finite
edge tests, and selection of a code tests its predicate and failure at
every smaller code. This is the rule \texttt{stoppedCarrierRouteAt}.
Truncation at $t$ gives the same birth field from every horizon $T\ge t$,
so every candidate predicate, and therefore the selected tuple, agrees.
The canonical reference uses the chosen root and the homogeneous bath;
selection is independent of the retention coins.

Partition by $k$ and by the finite subset of the fixed label space
forming $C_T$. On each chart, compact contact tests, next-mark evaluation
and least equal-time closure are Borel as in Section~\ref{def:sec:history};
the visit test uses compact subintervals before removal and the closed
deadline. The code tests above are measurable there. Integer horizons
patch by uniqueness. Apply Theorem~\ref{def:prop:remainder} to the
resulting ledger with its observed past appended: for any stopped event
$G$ and bounded measurable
test $f$ of the record and actual continuation,
\[
 \Ee[\ind_{G\cap\{k(\Hh)\ge1\}} f(\Hh,A_{\rm physical})]
 =\Ee[\ind_{G\cap\{k(\Hh)\ge1\}}\, \Ee_{P_{\Hh}^{\rm joint}}f(\Hh,A)] .
\]
More precisely this identity holds on each $\{k(\Hh)=k\}$ with its original
mass. Permute the observed live list to put the chosen key first and keep
the bijection of eligible packets. Paths, births, strictly post-birth
marks and the least simultaneous closure agree under this bijection.
Write $H^{\rm abs}$ for the uncut physical infectious target time. The
record reads a past hit directly from its strict-removal path intervals.
On one regular set for all cuts and finite deadlines $t\ge0$, the resulting
past-inclusive wait satisfies
$\{H_A\le t\}=\{H^{\rm abs}\le\sigma+t\}$ on the original sample.
Consequently the latter event on each original stopped restriction has
mass $\int P_h^{\rm phys}(H_A\le t)\,m_B(dh)$. In particular a hit exactly at the
deadline counts; approach to a target only at removal does not suffice. A countable determining
class for the path/record law fixes one exceptional set of $h$ for the given
$\sigma$. The measurable experiment on each remaining $h$ works at every $T$.
\end{proof}

\section{Unused clock prefixes and the density}\label{C:sec:clock}
Fix the stopped record $h$. In the canonical comparison write
$\mathcal R_x$ for the field generated by the homogeneous bath geometry,
the chosen root's path, and the reference births and causal clock suffixes
on these labels. A suffix contains the positive-time marks from birth
onward and is empty for an unborn label. The record may extend through the
entire reference future. Embed its labels in $I_k$ by sending the single
root to its chosen slot and each bath label to its original slot.
Let $\mathcal G_h$ add to $\mathcal R_x$ the paths of the other inherited
roots. This coupled record is still coin-free.

For either comparison, at horizon $T$ expose the full coupled geometry,
retention coins (hence their flags), clocks of actual-only roots, the causal record of the
chosen reference, and unused prefixes of labels off its selected route.
Call this field $\Kk_T$. On a nonhit or failed retention one may reveal all
clocks. In the canonical comparison $\mathcal R_x\subseteq\mathcal G_h
\subseteq\Kk_T$. An ordinary one-root causal event reads only
$\mathcal R_x$: it has no actual-only-root coordinates or retention
flags and does not inspect a selected label's unused prebirth marks.

\begin{lemma}[The missing Poisson intervals]\label{C:lem:prefix}
On $L_T$, conditional on $\Kk_T$, the route labels' positive-time marks in
$(0,\beta_j)$ are independent rate-$\alpha$ Poisson processes on those
intervals. The finite solver of Lemma~\ref{C:lem:core} computes the physical hit,
controlled count and cost through $T$ from these marks and the known data.
\end{lemma}
\begin{proof}
Fix the geometry, all coins, and all clocks exterior to $C_T$. The remaining
bath clocks have their original product law since the roster depends only on
geometry. Actual-only root clocks may be exposed throughout. On the finite
roster reveal
the effective clock of each newly infected reference label at its infection
time. The decision to acquire that label, including its identity and time,
was reached without querying its clock. Its independent Poisson clock splits
at this known time into an earlier restriction and independent future marks.
Leave the former unread. Process equal-time births in their finite causal
order. The reference never returns to a stored prefix. Conditional on the
resulting record, one may therefore fill each stored prefix independently
with a fresh clock cut at its recorded birth. The route is measurable in that
record, so revealing the off-route prefixes leaves the product law on the
remaining intervals. Almost surely no selected label has an atom at its own
reference birth, since this time is decided without its pre-acquisition
clock. The mark at the birth endpoint, if present in the representation,
is assigned to the exposed suffix.

Here one can run the finite clock exchange on its roster for all times. On a
hit by $T$ the selected birth times equal the full birth times. More precisely,
condition on the geometry and coins, the exterior clocks, the finite reference
record and its off-route prefixes. On $L_T$ this finer information determines
all clocks except the selected prefixes. Erase those prefixes and assemble the
full population. The reconstructed full reference record agrees also after
$T$. The erased marks preceded their labels' reference births, the births and
states through $T$ agree, and all later paths and marks are shared.
Finite-horizon uniqueness on each larger integer interval justifies this
reconstruction for the entire future. Thus the full reference record and the
true off-route clocks are measurable in the finer information. The identities
and endpoints of the missing intervals are already $\Kk_T$-measurable.
Taking conditional expectation back to $\Kk_T$ gives the stated kernel.
Actual-only roots may be omitted from the finite reference. If an implementation
uses a common roster, give those roots dummy reference paths outside range of
every genuine core path on $[0,T]$. Nothing depends on how that auxiliary
reference behaves after $T$.

The actual births and hit sublevels through $T$ coincide on each
remaining-prefix realization by Lemma~\ref{C:lem:core}. Thus $b_i<s$, the live
state at $s-$, and whether an actual hit occurred strictly before $s$ all
agree in the two computations. This identifies the integrands below both at
times charged by a clock and in the time integral, and hence the density on
the physical sample.
\end{proof}

\begin{theorem}[Conditional clock law]\label{C:thm:c1}
For almost every such stopped record $h$ and each finite $T$, let $N_T^*$ and
$V_T$ be the controlled count and cost in \eqref{C:eq:controller}, active on
$L_T$. The horizon-$T$ tilted law
\begin{equation}\label{C:eq:density}
 Z_T=e^{V_T}\ind_{\{N_T^*=0\}},\qquad
 \Ee_{P_h^{\rm joint}}[Z_T\mid\Kk_T]=1,\qquad \mathrm dQ_{h,T}=Z_T\,\mathrm dP_h^{\rm joint}
\end{equation}
preserves the complete causal reference record, the retention coins and the
off-route prefixes. The precise conditioning field $\Kk_T$ is given in
Section~\ref{C:sec:clock}. Under $Q_{h,T}$, $L_T$ implies $H_A\le H_B$ almost
surely. In the shared-bath experiment this applies on every reference hit by $T$.
For every joint measurable event $E$,
\begin{align}
 P_h^{\rm joint}(E\cap\{N_T^*=0\})&=\Ee_{Q_{h,T}}[e^{-V_T}\ind_E],\label{C:eq:inverse}\\
 D(Q_{h,T}\Vert P_h^{\rm joint})&=\Ee_{Q_{h,T}}V_T
 \le\alpha\Ee_{P_h^{\rm joint}}[\beta_*\ind_{L_T}].\label{C:eq:entropy}
\end{align}
\end{theorem}

\begin{theorem}[Canonical comparison]\label{C:thm:c2}
At almost every such $h$, for every $T\ge0$ and every $F\in\mathcal R_x$ contained in $\{H_B\le T\}$,
\begin{equation}\label{C:eq:strong}
 P_h^{\rm joint}\big(F\cap E_\gamma\cap\{H_A\le H_B\}\big)
 \ \ge\ \Ee_{\can,x}[\ind_F e^{-\alpha\beta_*}W_h(\gamma)] .
\end{equation}
In particular, the conditional physical probability $P_h^{\rm phys}(H_A\le T)$ is at
least the right hand side. This last marginal inequality also holds for any
measurable subevent of a canonical hit, even one revealing latent marks, by
bounding its nonnegative reference expectation by that of the whole hit event.
The joint event estimate in \eqref{C:eq:strong} uses the causal reference field.
The expectation uses a homogeneous one-root epidemic
from the selected position $x$, at the original rate $\alpha$. For every $s>0$,
\begin{align}
 \Ee_{P_h^{\rm phys}}e^{-sH_A}
 &\ge \Ee_{\can,x}[e^{-sH_B-\alpha\beta_*}W_h(\gamma)\ind_{\{H_B<\infty\}}]
 \label{C:eq:lap1}\\
 &\ge \Ee_{\can,x}[e^{-(s+\alpha)H_B}W_h(\gamma)\ind_{\{H_B<\infty\}}].
 \label{C:eq:lap2}
\end{align}
Here $e^{-s\infty}=0$. In \eqref{C:eq:entropy} the last bound in the canonical
experiment equals $\alpha\Ee_{\can,x}[\beta_*W_h(\gamma)\ind_{\{H_B\le T\}}]$.
\end{theorem}

\begin{proof}[Proof of Theorem~\ref{C:thm:c1}]
On $L_T$ let $J(s-)$ be the largest index of a route particle infected in $A$
strictly before $s>0$. It exists since the common root has birth zero.
The index remembers every prior acquisition. Write $b_i^A,d_i^A$ for actual
births and removals. Put
\begin{align}
 a_j(s)&=\ind_{L_T}\ind_{\{j=J(s-)\}}\ind_{\{b^A_{i_j}<s\le d^A_{i_j}\}}
          \ind_{\{s<\beta_j\}}\ind_{\{s\le H_A\wedge H_B\}},\notag\\
 N_t^*&=\sum_{j=0}^m\int_{(0,t]}a_j(s)\dd\Pi_{i_j}(s),\qquad
 V_t=\alpha\int_0^t\sum_{j=0}^m a_j(s)\dd s,\qquad 0\le t\le T .
 \label{C:eq:controller}
\end{align}
Take all integrands zero off $L_T$ and whenever the elapsed record already contains a hit. In the latter case $H_A=0$ and the ordering is automatic. Conditional on $\Kk_T$, reveal the remaining
prefixes in elapsed-time order. The finite actual solver through $s$ uses only
their restrictions through $s$. Hence actual births, removals and hits are
stopping times in this filtration. Live status and the running index at $s-$
are predictable, as is the indicator of the interval through a stopping time.
The reference cutoffs are known. Lemma~\ref{C:lem:prefix} makes $V$ the
compensator of $N^*$. At most one label is controlled at each time, giving
\begin{equation}\label{C:eq:cost}
 0\le V_T\le\alpha(\beta_*\wedge H_A)\ind_{L_T}\le\alpha T .
\end{equation}
Conditionally on the selected prefixes' exposed data, this suppresses a predictable clock intensity to zero; compare~\cite[Proposition~4.3, (14) and Theorem~4.5]{Jacod1975} and~\cite[Definition~2.1 and Lemma~2.2]{SokolHansen2015}.

Before the first controlled mark, $Z_t=e^{V_t}\ind_{\{N_t^*=0\}}$ has
differential $Z_{t-}\dd V_t$. At the first mark it jumps to zero and stays
there. The compensator of that jump cancels the continuous differential.
This gives a local martingale starting at one. Since $Z_t\le e^{\alpha T}$ it
is a true martingale on each conditional fiber. To reassemble the original law,
let $\nu_h$ be the law of the exposed record, with its finite roster, and let
$\kappa_k$ be its missing-prefix kernel from Lemma~\ref{C:lem:prefix}. Off $L_T$
the density is identically one. For every bounded Borel test $g$ of the
exposed record $K$,
\[
 \Ee_{P_h^{\rm joint}}[g(K)Z_T]
   =\int g(k)\left(\int Z_T(k,\pi)\,\kappa_k(\mathrm d\pi)\right)\nu_h(\mathrm dk)
   =\int g(k)\,\nu_h(\mathrm dk).
\]
The integral over $k$ includes every finite roster and every coin outcome.
This proves \eqref{C:eq:density} on the original coupling, preserves $\Kk_T$,
and gives $N_T^*=0$ almost surely under $Q_{h,T}$.

Work on $L_T\cap\{N_T^*=0\}$ until a hit. When the largest acquired index first
becomes $j$, its label is live, having just acquired infection, possibly in the
initial closure. While it remains largest it cannot be removed strictly before
$\beta_j$, since such a mark would be counted. Its clock has no atom at its own
reference birth almost surely. From $\beta_j$ through its outgoing contact at
$\beta_{j+1}$ (through $H_B$ for the terminal carrier) its clock also has no mark,
by the reference transmission rule. Inductively the largest acquired index at
$\beta_j$ is at least $j$. If it is already greater, the next index requirement
has been met. Otherwise either a higher index is acquired before the outgoing
contact or $j$ is live at that contact. In the latter case a child still
unacquired is actually susceptible because the route was retained, and it is
infected at the contact. For equal-time edges take the finite contact closure
at that time. The terminal index cannot be overtaken and its shared motion
visits $D$ while live, unless $A$ hit earlier. This includes a root-only route.

The Poisson control cost $q\log q-q+1$~\cite[Section~2.1]{BudhirajaDupuisMaroulas2011} equals one during suppression and zero at the original intensity.

Multiplying $Z_T$ by $e^{-V_T}\ind_E$ proves \eqref{C:eq:inverse} for every joint
event, including those looking beyond $T$. Under $Q_{h,T}$, $\log Z_T=V_T$
almost surely. Equation~\eqref{C:eq:cost} and preservation of $\Kk_T$ yield
\eqref{C:eq:entropy}. The measures $Q_{h,T}$ are horizon specific.
\end{proof}

\begin{proof}[Proof of Theorem~\ref{C:thm:c2}]
On $F\cap E_\gamma$ the tilted hit ordering holds. Apply \eqref{C:eq:inverse}
to $F\cap E_\gamma\cap\{H_A\le H_B\}$ and use \eqref{C:eq:cost} to get
\[
 P_h^{\rm joint}(F\cap E_\gamma\cap\{H_A\le H_B\})
 \ge \Ee_{Q_{h,T}}[e^{-\alpha\beta_*}\ind_F\ind_{E_\gamma}]
 = \Ee_{P_h^{\rm joint}}[e^{-\alpha\beta_*}\ind_F\ind_{E_\gamma}].
\]
The equality uses preservation of the joint reference and coin record. Under
$P_h^{\rm joint}$ the canonical record and route are determined before reading the coins.
Dropping the unused actual-only roots leaves the product law of precisely
the chosen root motion, the homogeneous bath and their clocks. On its
finite SI core the reduced solver has the same births and causal edges
by uniqueness. Extend the reduced birth field by infinity on the
ineligible slots. It now agrees with the joint birth field everywhere;
paths and suffixes agree on every born slot. Both edge and terminal
predicates ignore unborn slots. Hence the graph layers, parent tests
and all admissible tuple codes agree on the same $I_k$. Taking the very
same minima gives identical words, terminal births and retention
factors on the two realizations. The background route labels are distinct. Their conditional probability of
joint retention is exactly $W_h(\gamma)$. This proves \eqref{C:eq:strong} in the joint fiber. Integrating its
deadline consequence over any original stopped-event and live-count
restriction, using Section~\ref{C:sec:core}, gives the lower bound on
the uncut physical event $\{H^{\rm abs}\le\sigma+T\}$. The same operation
on the discounted wait gives both inequalities over that restricted
original law. The coin integral also gives
the last entropy bound. For $u\in[0,\infty]$,
$e^{-su}=\int_0^\infty s e^{-sT}\ind_{\{u\le T\}}\dd T$.
Apply Tonelli to the horizon inequalities. The route, its terminal birth and
the product are the same for all $T\ge H_B$, giving \eqref{C:eq:lap1}.
The inequality $\beta_*\le H_B$ gives \eqref{C:eq:lap2}.
\end{proof}

\begin{corollary}[A geometry-dependent cost]\label{C:cor:geometry-cost}
In the canonical experiment, let $s_i=\inf\{u\ge0:i\in C_u\}$ denote the
earliest possible SI arrival from any actual root in the full bath.
On a reference hit put
\[
 U(\gamma)=\left|\bigcup_{j=0}^m [s_{i_j},\beta_j)\right|.
\]
Here $|\cdot|$ denotes length. For $F\in\mathcal R_x$ as in
Theorem~\ref{C:thm:c2}, and more generally for
$F\in\mathcal G_h$ contained in $\{H_B\le T\}$, one has
\[
 P_h^{\rm joint}(F\cap E_\gamma\cap\{H_A\le H_B\})
 \ \ge\ \Ee_{P_h^{\rm joint}}[\ind_F e^{-\alpha U(\gamma)}W_h(\gamma)].
\]
The integrand reads only the coupled coin-free record. The expectation
integrates the canonical one-root input jointly with the independent
motions of the other $k-1$ roots, from their positions in $h$.
\end{corollary}
\begin{proof}
Every actually infected label has a chronological SI ancestry in the full
geometry. If $a_j(s)>0$, this gives $s_{i_j}\le b_{i_j}^A<s<\beta_j$.
Only one index is controlled at a time. Thus $V_T\le\alpha U(\gamma)$ on
$L_T$, and $U(\gamma)\le\beta_*$. Each SI arrival is measurable by testing
membership at rational later times. The interval union reads the full geometry
and the exact tuple selected in Section~\ref{C:sec:core} before any
coins. Its endpoints use the same labels and birth times in this full
SI geometry. Conditioning on $\mathcal G_h$ therefore integrates the
distinct-label retention indicators as in
\eqref{C:eq:strong}, giving the improved bound. This estimate gives no general
sublinear bound on $U(\gamma)$.
\end{proof}

\paragraph{Why the two references give different implications.}
Take $\sigma=0$ and the positive-probability record that the initial root is
isolated in the range-$r$ graph. Its probability is
$\exp(-\lambda |B(0,r)|)$. Set $D=\overline B((r/2)e_1,r/8)$.
The actual infective at time zero is the origin, outside $D$. Local finiteness
on $[0,1]$ and continuity give $P_h^{\rm phys}(H_A=0)=0$. In the canonical reference, a
Poisson point in $D$ is infected at time zero, so
$P_h^{\rm joint}(H_B=0)=1-e^{-\lambda |D|}>0$. No $Q\ll P_h^{\rm joint}$ preserving the canonical
reference law can enforce $H_A\le H_B$ on every reference hit by $T$, even
for positive $T$. The stopped profile vanishes almost everywhere in $D$ in
this example. Thus a canonical hit can require a label whose retention probability is zero.

\section{Asymptotic shape and open problems}
The inner and outer physical envelopes describe subsequential behavior. Equality of these envelopes for one surviving outbreak would require control of its actual passage clocks on the same favorable event. A reference metric can have a deterministic shape under stationarity and integrability~\cite{Bjorklund2010}. Here the inherited live particles, permanent removals and susceptible deficit affect the cost of continuing a route. The carrier comparison keeps these costs explicit, but supplies no uniform sublinear bound on their accumulation. A restart-defect estimate of the kind available for essential hitting times in the contact process~\cite{GaretMarchand2012} would need an argument for this inherited environment. Deterministic physical shape, convergence of the actual directional
speeds, and ballistic growth on every survivor remain open. In particular
neither a late mean gain estimate nor summable centered gain deviations
for actual passage clocks follow from the comparisons above. The
permanent-conversion shape theorem of Kesten--Sidoravicius \cite{KS}
concerns a different dynamics.

\appendix
\section{One-sided and raw packets}\label{H:app:coordinates}
Write $x=X(0)$ and send $(X,Q)$ to $(x,(X(s\vee0)-x)_{s\in\R},
\widetilde Q)$, extending the clock by zero on negative times. Restriction
and addition of $x$ give the Borel inverse on the Borel image. For whole-packet
weights the inverse retains any atom of $Q$ at zero. Push forward the base,
the weight on its image, and the independent tagged root. Birth tags and
multiplicities survive this change of coordinates, as do all contact tests
and clock counts on $(b,u]$. Thus pulling the raw exterior back gives
$K_{t,h}$. Testing also against an arbitrary bounded measurable function
of the root recovers the root-conditional identity in
Lemma~\ref{H:lem:history}.
The detailed correspondence for the admissible weighted solver is documented in the accompanying \href{https://github.com/amirsepehri/brownian-sir-lean/blob/7ed861a18b01c0aa15fb359e45beea3da48807f8/verification/paper-III/lemma-3-1/packet-coordinates.tex}{formal-verification repository}.

\section*{AI assistance and formal verification}
AI-assisted tools were used in the development of mathematical arguments, preparation of the manuscript, and formalization in Lean.

The principal results have been formally verified in Lean at their stated mathematical scope. The formal proofs sometimes differ from those presented in the manuscript, where we have used shorter arguments drawing on existing results in the literature. The formalization, statement correspondence, and build instructions are available in the \href{https://github.com/amirsepehri/brownian-sir-lean/blob/7ed861a18b01c0aa15fb359e45beea3da48807f8/BrownianSIR/PaperIII.lean}{accompanying verification repository}. The authors take full responsibility for the mathematical arguments, accuracy, and final text.


\begin{thebibliography}{99}
\bibitem{def:Main} Amir Sepehri and Mehdi Afshar. \emph{Survival, propagation, and herd immunity in Brownian SIR Epidemics}. Manuscript (2026).

\bibitem{def:HL}
Hartarsky, I., Lichev, L.:
Brownian snails with removal die out in one dimension.
Electron. Commun. Probab. \textbf{28}, paper no.~45, 8 pp. (2023),
\url{https://doi.org/10.1214/23-ECP551}.

\bibitem{BerardRamirez2016}
Jean B\'erard and Alejandro Ram\'irez.
\emph{Fluctuations of the front in a one-dimensional model for the spread of an infection}.
Annals of Probability \textbf{44} (2016), no.~4, 2770--2816.
\url{https://doi.org/10.1214/15-AOP1034}.

\bibitem{Bjorklund2010} Michael Bj\"{o}rklund. \emph{The asymptotic shape theorem for generalized first passage percolation}. Annals of Probability 38 (2010), 632--660. \url{https://doi.org/10.1214/09-AOP491}.

\bibitem{BudhirajaDupuisMaroulas2011} Amarjit Budhiraja and Paul Dupuis and Vasileios Maroulas. \emph{Variational representations for continuous time processes}. Annales de l'Institut Henri Poincar\'{e}, Probabilit\'{e}s et Statistiques 47 (2011), 725--747. \url{https://doi.org/10.1214/10-AIHP382}.

\bibitem{CQZ} R. Cowan, M. Quine and S. Zuyev. \emph{Decomposition of gamma-distributed domains constructed from Poisson point processes}. Adv. Appl. Probab. 35 (2003), 56--69. \url{https://doi.org/10.1239/aap/1046366099}.

\bibitem{DSV} K. Dzhaparidze, P. Spreij and E. Valkeila. \emph{Information concepts in filtered experiments}. Teor. Imovirnost. ta Matem. Statyst. 67 (2002), 38--56. \url{https://staff.fnwi.uva.nl/p.j.c.spreij/information-compressed.pdf}.

\bibitem{GaretMarchand2012} Olivier Garet and R\'{e}gine Marchand. \emph{Asymptotic shape for the contact process in random environment}. Annals of Applied Probability 22 (2012), 1362--1410. \url{https://doi.org/10.1214/11-AAP796}.

\bibitem{HowardEtAl2020} Steven R. Howard and Aaditya Ramdas and Jon McAuliffe and Jasjeet Sekhon. \emph{Time-uniform Chernoff bounds via nonnegative supermartingales}. Probability Surveys 17 (2020), 257--317. \url{https://doi.org/10.1214/18-PS321}.

\bibitem{Jacod1975} Jean Jacod. \emph{Multivariate point processes: predictable projection, Radon-Nikodym derivatives, representation of martingales}. Zeitschrift f\"{u}r Wahrscheinlichkeitstheorie und verwandte Gebiete 31 (1975), 235--253. \url{https://doi.org/10.1007/BF00536010}.

\bibitem{LastPeccatiYogeshwaran}
Last, G., Peccati, G., Yogeshwaran, D.:
Phase transitions and noise sensitivity on the Poisson space via stopping sets and decision trees.
Random Structures Algorithms \textbf{63}, 457--511 (2023),
\url{https://doi.org/10.1002/rsa.21136}.

\bibitem{LastPenrose}
Last, G., Penrose, M.:
Lectures on the Poisson Process.
Institute of Mathematical Statistics Textbooks, vol.~7,
Cambridge University Press, 2017.

\bibitem{Leskela} L. Leskel\"a. \emph{Information divergences and likelihood ratios of Poisson processes and point patterns}. IEEE Trans. Inform. Theory 70 (2024), 9084--9101. \url{https://doi.org/10.1109/TIT.2024.3472448}.

\bibitem{Lindenstrauss} E. Lindenstrauss. \emph{Pointwise theorems for amenable groups}. Electron. Res. Announc. Amer. Math. Soc. 5 (1999), 82--90. \url{https://doi.org/10.1090/S1079-6762-99-00065-7}.

\bibitem{MortersPeres} P. M\"orters and Y. Peres. \emph{Brownian Motion}. Cambridge University Press (2010). \url{https://doi.org/10.1017/CBO9780511750489}.

\bibitem{PaperII} Amir Sepehri and Mehdi Afshar. \emph{Intrinsic well-posedness and strong Markov dynamics of Brownian SIR Epidemics}. Manuscript (2026).

\bibitem{PrivVolume} N. Privault. \emph{Laplace transform identities for the volume of stopping sets based on Poisson point processes}. Adv. Appl. Probab. 47 (2015), 919--933. \url{https://doi.org/10.1239/aap/1449859794}.

\bibitem{Sly2021}
Allan Sly. \emph{On One-Dimensional Multi-Particle Diffusion Limited Aggregation}.
In \emph{In and Out of Equilibrium 3: Celebrating Vladas Sidoravicius},
M.~E.~Vares, R.~Fern\'andez, L.~R.~Fontes and C.~M.~Newman (eds.),
Progress in Probability, vol.~77, Birkh\"auser, Cham, 2021, 755--774.
\url{https://doi.org/10.1007/978-3-030-60754-8_31}.

\bibitem{SokolHansen2015} Alexander Sokol and Niels Richard Hansen. \emph{Exponential martingales and changes of measure for counting processes}. Stochastic Analysis and Applications 33(5) (2015), 823--843. \url{https://doi.org/10.1080/07362994.2015.1040890}.

\bibitem{Zuyev1999} Sergei Zuyev. \emph{Stopping sets: Gamma-type results and hitting properties}. Advances in Applied Probability 31 (1999), 355--366. \url{https://doi.org/10.1239/aap/1029955139}.

\bibitem{ZuyevReport} S. Zuyev. \emph{Stopping sets: Gamma-type results and hitting properties}. INRIA Research Report RR-3146 (1997). \url{https://radar.inria.fr/rapportsactivite/RA97/mistral/References.html}.

\bibitem{GL} G. Grimmett and Z. Li. Brownian snails with removal: epidemics
in diffusing populations. Electron. J. Probab. 27, paper 78 (2022).
\url{https://doi.org/10.1214/22-EJP804}.
\bibitem{DS} D. Dauvergne and A. Sly. The SIR model in a moving population:
propagation of infection and herd immunity. Comm. Pure Appl. Math.
\url{https://doi.org/10.1002/cpa.70054}.
\bibitem{KS} H. Kesten and V. Sidoravicius. A shape theorem for the spread of
an infection. Ann. of Math. 167 (2008), 701--766.
\url{https://annals.math.princeton.edu/2008/167-3/p02}.
\end{thebibliography}
\end{document}